\documentclass[11pt]{article}
\usepackage[T1]{fontenc}
\usepackage{amsmath, amssymb, amsthm, mathtools, geometry, fancyhdr, enumerate, graphicx, dsfont}
\usepackage[dvipsnames]{xcolor}
\usepackage{xurl}
\usepackage{hyperref}
\usepackage{cleveref}
\usepackage[all]{xy}
\usepackage{mlmodern}
\usepackage{mathrsfs}

\usepackage{etoolbox}
\makeatletter
\patchcmd{\@startsection}
  {\addpenalty\@secpenalty}
  {\ifstrequal{#1}{paragraph}
    {\addpenalty{0}}
    {\addpenalty\@secpenalty}}
  {}{\errmessage{Could not patch paragraph penalty}}
\makeatother

\hypersetup{hidelinks,pdftitle={Higman ideal as a Weil representation},
  pdfauthor={L.~Chang, Y.~Qi, Y.~Wang}}
\hypersetup{colorlinks=true,allcolors=Blue}
\theoremstyle{definition}
\newtheorem{thm}{Theorem}[section]
\newtheorem{cor}[thm]{Corollary}
\newtheorem{conj}[thm]{Conjecture}
\newtheorem{lem}[thm]{Lemma}
\newtheorem{rem}[thm]{Remark}
\newtheorem{prop}[thm]{Proposition}

\newtheorem{defn}[thm]{Definition}
\AddToHook{env/defn/begin}{%
  \pushQED{\qed}%
}
\AddToHook{env/defn/end}{\popQED}
\newtheorem{eg}[thm]{Example}

\newtheorem{conv}[thm]{Convention}
\newtheorem*{thm*}{Main Results}

\numberwithin{equation}{section}

\newcommand{\ch}{\operatorname{ch}}
\newcommand{\qch}{\operatorname{qch}}
\newcommand{\Tr}{\operatorname{Tr}}
\newcommand{\rad}{\operatorname{Rad}}
\newcommand{\eps}{\varepsilon}
\newcommand\lie[1]{\mathfrak{#1}}

\newcommand{\g}{\lie{g}}
\newcommand{\s}{\lie{sl}}

\newcommand{\C}{\mathbb{C}}

\newcommand{\Q}{\mathbb{Q}}
\newcommand{\Z}{\mathbb{Z}}

\newcommand{\X}{\mathbb{X}} %% weight lattice
\newcommand{\Y}{\mathbb{Y}} %% root lattice
\newcommand{\A}{\mathbb{A}}
\newcommand{\AW}{{W\backslash}\A}
\newcommand{\N}{\mathbb{N}}

\newcommand\lra{\longrightarrow}

\newcommand\ad{\mathrm{ad}}

\newcommand{\Ul}{{\mathsf{U}}}

\newcommand{\Hl}{{\mathsf H}}
\newcommand{\ul}{{\mathsf u}}

\newcommand{\St}{\mathrm{St}}
\newcommand{\HC}{\mathrm{HC}}
\newcommand{\Hig}{\mathrm{Hig}}

\newcommand{\zl}{{\mathsf z }}

\newcommand{\Hom}{\mathrm{Hom}}
\newcommand{\End}{\mathrm{End}}

\newcommand{\dmod}{\mbox{-}\mathrm{mod}}
\newcommand{\sgn}{\operatorname{sgn}}
\newcommand{\Img}{\operatorname{Im}}
\newcommand{\surj}{\mathrel{\mkern-2mu
    \xymatrix@1@M=0pt@C=1.5em{\ar@{->>}[r]&}
    \mkern-2mu}}

\newcommand{\stab}{\operatorname{Stab}}

\usepackage{color}

\newcommand{\SL}{\operatorname{SL}}
\newcommand{\GL}{\operatorname{GL}}

\usepackage{pifont}

\newcommand{\Wext}{W_{\ell, \mathrm{ext}}}
\newcommand{\id}{\operatorname{id}}
\newcommand{\ol}[1]{\overline{#1}}
\newcommand{\ot}{\otimes}
\newcommand{\cU}{\mathcal{U}}
\newcommand{\umod}{\ul\text{-mod}}
\newcommand{\bigUmod}{\Ul\text{-mod}}
\newcommand{\brkt}[1]{{\langle {#1} \rangle}}

\newcommand{\cC}{\mathcal{C}}
\newcommand{\cM}{\mathcal{M}}
\newcommand{\cN}{\mathcal{N}}

\newcommand{\sfP}{\mathsf{P}}
\newcommand{\sfR}{\mathsf{R}}
\newcommand{\sfS}{\mathsf{S}}

\newcommand{\bfm}{\mathbf{m}}
\newcommand{\bfn}{\mathbf{n}}
\newcommand{\bft}{\mathbf{t}}

\newcommand{\fs}{\mathfrak{s}}
\newcommand{\ft}{\mathfrak{t}}

\newcommand{\rhoAQ}{\widetilde{\mathcal{W}}_{(\A, Q)}}

\newcommand{\bigWeilS}{\mathcal{S}}
\newcommand{\bigWeilT}{\mathcal{T}}

\newcommand{\ourWeil}{\mathcal{W}}
\newcommand{\ourWeilS}{\ourWeil(\mathfrak{s})}
\newcommand{\ourWeilT}{\ourWeil(\mathfrak{t})}

\newcommand{\LM}{\mathcal{L}}
\newcommand{\LMS}{\mathcal{F}}
\newcommand{\LMT}{\mathcal{D}}
\newcommand{\LMProj}{\overline{\mathcal{L}}}

\newcommand{\zhig}{{\zl_{\Hig}}}
\newcommand{\HigProj}{\ol{\HigRep}}
\newcommand{\HigRep}{\mathcal{H}}

\newcommand{\Om}{\Omega}
\newcommand{\orb}{\Om}

\newcommand{\Aut}{\operatorname{Aut}}

\newcommand{\orbspace}{\operatorname{span}_{\C}(\AW)}
\newcommand{\PGL}{\operatorname{PGL}}

\newcommand{\De}{\Delta} 
\newcommand{\Ld}{\Lambda}
\newcommand{\ld}{\lambda}

\newcommand{\coxeter}{\mathsf{h}}
\renewcommand{\1}{\mathds{1}}

\title{The Higman ideal as a Weil representation}
\author{Liang Chang, You Qi and Yilong Wang}
\date{}

\begin{document}
\maketitle\thispagestyle{empty}
\begingroup
\renewcommand{\thefootnote}{}\makeatletter\let\@footnotetext\H@@footnotetext\renewcommand{\@makefntext}[1]{\noindent#1}\makeatother
\endgroup

\begin{abstract}
Let $\ul_q(\mathfrak{g})$ be the small quantum group of a simply-laced simple Lie algebra $\mathfrak{g}$ at a root of unity $q$ of odd order $\ell$, under mild restrictions on $\ell$. The Lyubashenko--Majid projective representation of the modular group $\mathrm{SL}_2(\mathbb{Z})$ on the center of $\ul_q(\mathfrak{g})$ preserves the Higman ideal. We show that the representation on the Higman ideal is isomorphic to the projectivization of the Weyl group invariant part of the Weil representation associated to the weight lattice of $\mathfrak{g}$ modulo $\ell$. We also give an explicit linear lifting that is isomorphic to this invariant Weil representation itself. Consequently, the projective representation and all of its linear liftings have the congruence property.
\end{abstract}

\tableofcontents

\section{Introduction}
Three-dimensional topological quantum field theories (TQFTs) give rise to (projective) representations of the mapping class groups of closed oriented surfaces.
Since the early 90s, the Reshetikhin--Turaev and Turaev--Viro constructions \cite{RT91,TV92} have provided a rich source of such representations from semisimple algebraic inputs.
Much of the work on these representations concerns their kernels and images, including the congruence property in genus one \cite{NS10,DLN15}, the asymptotic faithfulness \cite{And06}
and the finiteness \cite{Gus18} or density \cite{LW05} of their images in higher genus.

The study of mapping class group representations in the nonsemisimple setting dates back to the same period \cite{LM94,Lyu,Kerler95}.
Recent constructions of nonsemisimple TQFTs \cite{DRGG+22a,CGPV23,RW26} have renewed interest in these representations. 
In particular, the TQFTs of De Renzi et al.~\cite{DRGG+22a} recover Lyubashenko's
representations \cite{DRGG+22b}.

In this paper we focus on the torus, whose mapping class group is $\SL_2(\Z)$. 
In the semisimple setting, such representations enjoy strong arithmetic properties, most notably the \emph{congruence property}.
A finite-dimensional (projective or linear) representation of $\SL_2(\Z)$ has the congruence property if it factors through $\SL_2(\Z/n\Z)$ for some positive integer $n$. The least such $n$ is called its \emph{level}. 
Ng and Schauenburg \cite{NS10} proved that the projective $\SL_2(\Z)$ representation of a modular fusion category has the congruence property. 
Dong, Lin and Ng \cite{DLN15} showed that every linear lift is also a congruence representation. 
Moreover, these representations can be defined over cyclotomic fields and carry a natural Galois symmetry \cite{CG94,FSS95,DLN15}. 
These arithmetic properties play important roles in the study of modular fusion categories and their TQFTs, including various classification programs \cite{BNRW16, BNRW16b, NWZ22}.

The \emph{Weil representations} associated to finite quadratic modules (finite abelian groups equipped with a nondegenerate quadratic form) provide a uniform framework for studying congruence representations
of $\SL_2(\Z)$.
Given a finite quadratic module, the associated Weil representation, up to scalar factors, sends the generators
$\ft=\begin{pmatrix}1&1\\0&1\end{pmatrix}$ and
$\fs=\begin{pmatrix}0&-1\\1&0\end{pmatrix}$ of $\SL_2(\Z)$ to the diagonal matrix determined by the quadratic form and the Fourier matrix determined by the associated bicharacter, respectively. 
It is well known that all Weil representations of finite quadratic modules have the congruence property (see for example \cite{NWW}); conversely, by the classification of Nobs and Wolfart \cite{NW76}, every linear congruence representation of $\SL_2(\Z)$ is a subrepresentation of the Weil representation associated to some finite quadratic module (see also \cite{Sko25}).

In the nonsemisimple setting, Lyubashenko's construction yields a projective $\SL_2(\Z)$-action on $\End(\id_{\cC})$ for a modular tensor category $\cC$. 
In particular, when $\cC=\Hl\dmod$ for a finite-dimensional factorizable ribbon Hopf algebra $\Hl$, this
gives rise to a projective $\SL_2(\Z)$-action on the center $\zl(\Hl)$ of $\Hl$ \cite{LM94,Lyu,GR20}.
In this case, the congruence property can fail.
For example, a Dehn twist acts with infinite projective order on the center of the small quantum group $\ul_q(\s_2)$ when $q$ is a root of unity of odd order $\ell \ge 3$ \cite{DRGG+22b,MW25}.
Yet, Kerler \cite{Kerler95} conjectured that this center decomposes into two $\SL_2(\Z)$-invariant summands, one of which affords a representation with finite image.

To describe this summand, recall that the center of a finite-dimensional factorizable ribbon Hopf algebra $\Hl$ contains a distinguished ideal, the \emph{Higman ideal} $\zhig(\Hl) = \ad(\Ld)(\Hl) \subset \zl(\Hl)$, which is the image of $\Hl$ under the adjoint action of a left integral $\Ld$. It can be identified with the space of projective characters (see Section \ref{subsec:higman-definition}).
Cohen and Westreich \cite{CW} showed that it is invariant under the modular group action. 
Gainutdinov and Runkel \cite{GR20} extended this result to modular tensor categories.

For $\ul_q(\s_2)$, Chang, Kolt, Wang and Zhang \cite{CKWZ24} identified the finite-image summand in Kerler's conjecture with the Higman ideal.
Furthermore, they identified the projective representation on the Higman ideal with the even part of the Weil representation associated to a cyclic finite quadratic module, hence obtained the congruence property. 
They proposed the following:
\begin{conj}[{\cite[Conj.\ 5.3.4]{CKWZ24}}]
\label{conj:higman-congruence}
For every nonsemisimple modular tensor category over $\C$, the projective modular representation on its Higman ideal has a congruence kernel of level $\operatorname{ord}(T_{\mathrm{CW}})$, where $T_{\mathrm{CW}}$ is the Cohen--Westreich $T$-matrix.
\end{conj}

In this paper, we study the $\SL_2(\Z)$-action on the Higman ideal $\zhig(\ul)$ of the small quantum group $\ul:=\ul_q(\g)$, where $\g$ is a simply-laced complex simple Lie algebra, and $q$ is a primitive root of unity of odd order specified in \eqref{eq:assumptions}.
We show that the projective $\SL_2(\Z)$-representation on $\zhig(\ul)$ is isomorphic to the projectivization of a subrepresentation of the Weil representation associated to the most natural finite quadratic module given by the root system of $\g$, namely,
\[
  \A :=\X/\ell\X,\qquad Q(a):=q^{-(a,a)} \quad a \in \A, 
\]
where $\X$ is the weight lattice of $\g$ and $(-,-)$ is the invariant form normalized so that all roots have squared length 2. 
More precisely, via the Weil representation, $\SL_2(\Z)$ acts on the group algebra $\C[\A]$. 
Since the Weyl group $W$ preserves $Q$, the $W$-invariant subspace $\C[\A]^W$ is a subrepresentation $\ourWeil$ of the Weil representation.
Denote the projective $\SL_2(\Z)$-representation on $\zhig(\ul)$ by $\HigProj$. 
Then our main results can be summarized as follows (see Theorem \ref{thm:main-proj}, Theorem \ref{thm:main-linear} and Corollary \ref{cor:higman-congruence} for details).

\begin{thm*}
There is a linear isomorphism $\cU: \zhig(\ul) \to \C[\A]^W$ that implements 
\begin{itemize}
\item an isomorphism of projective representations of $\SL_2(\Z)$
\begin{equation*}
\cU: (\zhig(\ul), \HigProj) \xrightarrow[\mathrm{proj}]{\ \cong\ }  (\C[\A]^W, \ol{\ourWeil})
\end{equation*}
where $\ol{\ourWeil}$ is the projectivization of $\ourWeil$;
\item an isomorphism of linear representations of $\SL_2(\Z)$
\begin{equation*}
 \cU: (\zhig(\ul),\HigRep_{\varpi,\vartheta})
 \xrightarrow{\ \cong\ }
 (\C[\A]^W,\ourWeil),
\end{equation*}
where $\varpi, \vartheta \in \C^\times$ are certain scalars that lift $\HigProj$ to a linear representation $\HigRep_{\varpi,\vartheta}$.
\end{itemize}
Moreover, $\HigProj$ and every linear lifting of it have the congruence property.
\end{thm*}

The main ideas of the proofs are briefly outlined as follows. 
To construct $\cU$, we lift the orbit-sum basis $\{h_\Om := \sum_{a \in \Om} e_a\}_{\Om \in \AW}$ of $\C[\A]^W$ to the complexified Grothendieck ring $\sfR$ of $\ul$ via a surjective ring homomorphism \eqref{eq:ol-ch}, and multiply the lifts by the class of the Steinberg module $\St$. 
The resulting elements $p_\Om$ form a basis of the ideal $\sfP \subseteq \sfR$ spanned
by projective classes (Section \ref{subsec:orb-basis}), and $\{z_{\Om} := \phi^{-1}(\qch_{p_\Om})\}_{\Om}$ constitutes a basis for $\zhig(\ul)$, where $\phi$ is the Radford isomorphism, and $\qch$ is the quantum character. 
We define $\cU$ by 
\begin{equation*}
    \cU: \zhig \to \C[\A]^W, \quad \cU(z_{\Om}) = h_{\Om}.
\end{equation*}
The main technical difficulty is to show that $\cU$ intertwines the actions of $\fs^{-1}$, which on $\zhig$ is the quantum Fourier transform $\LMS$ \eqref{eq:qFT}, and on $\C[\A]^W$ is the inverse $S$-matrix $\bigWeilS^{-1}|_{\C[\A]^W}$ \eqref{eq:orbit-F-inverse}. To this end, we transport $\LMS$ to $\ul^*$ via the Radford map and show that evaluating a transformed quantum character at the pivot gives, up to a common nonzero scalar, the Steinberg multiplicity (Section \ref{subsec:St-mult}).
Applying this identity to $[V]p_\Om$ as $V$ varies over $\ul$-modules, we show that the matrix coefficients of $\LMS$ match with $\bigWeilS^{-1}|_{\C[\A]^W}$ up to a scalar.

Finally, we emphasize that the Steinberg module thus plays two complementary roles in our proof. Multiplication by its class identifies $\C[\A]^W$ with $\sfP$, while taking its multiplicity corresponds, under this
identification, to extracting the coefficient of $e_0$ in the invariant group ring $\C[\A]^W$.

\paragraph{Organization of the paper}
In Section \ref{sec:reps}, we briefly review the construction of the Weil representations and the projective $\SL_2(\Z)$-representations on the centers of factorizable ribbon Hopf algebras.
In Section \ref{sec:quantum}, we set up conventions for quantum groups and their representations, emphasizing the linkage principle.
Section \ref{sec:projectives} constitutes the technical heart of the paper, where a special basis for $\sfP$ is given to define the isomorphism $\cU$, and the Steinberg multiplicity functional is studied in detail.
Finally, in Section \ref{sec:main}, we state and prove the main results of the paper.

\subsection*{Acknowledgements.} The authors are grateful to Anna Lachowska for generously taking the time to discuss her previous papers with us. 
Part of this work was carried out when the authors visited BIMSA and Tsinghua Sanya International Mathematics Forum (TSIMF). 
Y.~Q.~is partially supported by the Simons Foundation and the National Science Foundation (DMS-2401376). 
Y.~W.~is supported by the National Natural Science Foundation of China (Grant Nos.~12301045 and 12571041).

\subsection*{AI Statement.} 
Generative AI tools are used to help with computations, manuscript editing, and exploring the literature. The key ideas and the strategy of the proofs belong to the authors. Except for the Introduction and the Appendix, all the other sections of the paper are human-written. All the mathematical content of the paper is fully understood and carefully verified. The authors take full responsibility for the paper.

\section{Two representations of \texorpdfstring{$\SL_2(\Z)$}{}}\label{sec:reps}
In this section, we give a brief review of the Weil representations and the projective $\SL_2(\Z)$-representations on the centers of factorizable ribbon Hopf algebras. In this paper, for any vector space $V$ over $\C$, we denote its linear dual by $V^* = \Hom_{\C}(V, \C)$.

\subsection{Weil representations for finite quadratic modules}\label{subsec:weil}
Let $\A$ be a finite abelian group. A quadratic form on $\A$ is a function $Q: \A \to \C^{\times}$ such that 
\begin{enumerate}
    \item[(1)] $Q(-a)=Q(a)$ for all $a \in \A$, and 
    \item[(2)] the function $B: \A\times \A\to \C^{\times}$, $B(a,b):=\frac{Q(a)Q(b)}{Q(a+b)}$ is a bicharacter on $\A$. 
\end{enumerate}
If $B$ is nondegenerate, i.e., if $a \mapsto B(a, -)$ is an isomorphism between $\A$ and its character group, then the pair $(\A, Q)$ is called a \emph{finite quadratic module}.

Let $(\A, Q)$ be a finite quadratic module, and let $\C[\A]$ be the group algebra of $\A$ with basis $\{e_a:a\in \A\}$ and multiplication $e_ae_b=e_{a+b}$. Equip this space with the Hermitian inner product for which the $e_a$'s are orthonormal. Denote $N := |\A|$, and define operators $\bigWeilS, \bigWeilT \in \GL(\C[\A])$ by 
\begin{equation}\label{eq:weil}
 \bigWeilS e_a := \frac1{\sqrt N}\sum_{b\in \A} B(a,b) e_b,
\qquad \bigWeilT e_a :=Q(a) e_a.
\end{equation}
Since $B$ is a nondegenerate symmetric bicharacter, the orthogonality of characters of $\A$ shows that $\bigWeilS$ is unitary and that
\begin{equation}\label{eq:weil-inverse}
\bigWeilS^{-1} e_a = \frac1{\sqrt N}\sum_{b\in \A} B(a,b)^{-1} e_b,
\qquad \bigWeilS^2 e_a = e_{-a}.
\end{equation}
Moreover, we have
\begin{equation}\label{eq:weil-relations}
(\bigWeilS\bigWeilT)^3 = \Gamma(Q) \cdot \bigWeilS^2,\qquad \bigWeilS^4=\id,
\end{equation}
where 
\(\Gamma(Q) := \frac{1}{\sqrt N}\sum_{a \in \A} Q(a)\)
is the (normalized) Gauss sum of $Q$. Indeed, the second equality follows from \eqref{eq:weil-inverse}. For the first one, note that the definition of $B$ and $Q(-d) = Q(d)$ give $Q(b)B(b,d) = Q(b-d)/Q(d)$ for all $b, d \in \A$, so that
\begin{equation*}
\bigWeilS\bigWeilT\bigWeilS e_a = \frac1N\sum_{c \in \A}\Big(\sum_{b\in \A} Q(b)B(b,a+c)\Big)e_c = \frac{\Gamma(Q)}{\sqrt N}\sum_{c\in \A}\frac{1}{Q(a+c)}\,e_c = \Gamma(Q)\cdot\bigWeilT^{-1}\bigWeilS\bigWeilT^{-1}e_a.
\end{equation*}
Hence $(\bigWeilT\bigWeilS)^3 = \Gamma(Q)\cdot\bigWeilS^2$, and conjugating by $\bigWeilS$ (which commutes with $\bigWeilS^2$) gives the first equality in \eqref{eq:weil-relations}. It is well-known (see, for example, \cite[App.\ 4]{MH}) that when $N$ is odd, then $\Gamma(Q)^4 = 1$.

Recall that the modular group $\SL_2(\Z)$ is generated by
\begin{equation}
\fs = \begin{pmatrix}0 & -1\\ 1 & 0\end{pmatrix}
\quad\text{and}\quad    
\ft = \begin{pmatrix}1 & 1\\ 0 & 1\end{pmatrix}
\end{equation}
satisfying the defining relations $\fs^4 = \id$ and $(\fs\ft)^3 = \fs^2$. So when $N$ is odd, the assignments 
\begin{equation}\label{eq:weil-st}
\fs \mapsto \Gamma(Q)^{-1} \cdot \bigWeilS, \qquad    
\ft \mapsto \bigWeilT
\end{equation}
determine a linear representation of $\SL_2(\Z)$.

\begin{defn}
Let $(\A, Q)$ be a finite quadratic module such that $|\A|$ is odd. The linear representation of $\SL_2(\Z)$
\begin{equation}
\rhoAQ: \SL_2(\Z) \to \GL(\C[\A])
\end{equation} 
determined by \eqref{eq:weil-st} is called the \emph{Weil representation} associated to $(\A, Q)$.
\end{defn}

\begin{rem}\label{rem:mtc}
When $|\A|$ is even, the assignments \eqref{eq:weil-st} may not give rise to a linear representation of $\SL_2(\Z)$. However, they do define a projective representation of $\SL_2(\Z)$, which can be further rescaled to a linear one. These $\SL_2(\Z)$-representations are closely related to those associated to semisimple modular tensor categories and their topological field theories (TFTs). See, for example, \cite[Sec.\ 2]{NWW} and the references therein for details.
\end{rem}

Throughout this paper, we will use the running example of quantum $\mathfrak{sl}_2$ at a root of unity to better illustrate the general theory. We start with the associated quadratic datum at a primitive $ \ell$-th root of unity $q$.

\begin{eg}[{A running example}] 
Let $\X=\Z$ be the rank-one free abelian group, and $\Y=2\Z\subset \X$ be the sublattice 
generated by $2$.  Equip $\X$ with the bilinear form
\[
(~\mbox{-}~,~\mbox{-}~):\X\times \X\to \frac{1}{2}\Z,\quad (a,b):=\frac{ab}{2}.
\]
For any odd integer $\ell>1$, we set
\[
 \A=\Z/\ell\Z\cong \X/\ell \X\cong \Y/\ell \Y.
\]
Elements of $\A$ will be denoted $\bar{a}$, where $a$ is a lift of $\bar{a}$ to $\X$. Then multiplication by $2$ is invertible on $\A$, and we will denote the inverse map by $\frac{1}{2}$ as usual. 
Let $q$ be a primitive $\ell$th root of unity. The above bilinear pairing descends to a quadratic form $Q$ on $\A$ by
\[
Q(\bar{a}):=q^{-\frac{a^2}{2}},\quad B(\bar{a},\bar{b})=\frac{Q(\bar a)Q(\bar b)}{Q(\bar a+\bar b)}=q^{ab}, \quad (\bar a,\bar b)=\frac{ab}{2}~\mod \ell.
\]
Here and below, a fractional power $q^{m/2}$ with $m \in \Z$ stands for $q^{m\cdot\frac{\ell+1}{2}}$, where $\frac{\ell+1}{2}$ is the inverse of $2$ modulo $\ell$.

We will return to these data repeatedly throughout this work, usually taking $\ell=5$ for numerical examples.

The symmetry group $S_2=\{1,w_0\}$, where $w_0(a)=-a$, preserves these data. In particular, it descends to a symmetry group of the pair $(\A, Q)$. Furthermore, for any integer $a$, its residue $\bar{a}\in \A$, and its orbit  $\{\bar{a},-\bar{a}\}$ are three distinct objects. This simple observation motivates us to consider more general lattices with finite automorphisms. 
\end{eg}

\paragraph{Invariant subspace under isometry.} 
For the rest of the paper, we assume every finite quadratic module $(\A, Q)$ has odd $N = |\A|$. 

Let $\Aut(\A, Q) := \{w \in \Aut(\A) : Q(wa) = Q(a)\ \forall a \in \A\}$ be the group of automorphisms of $\A$ preserving $Q$, and let $W \leq \Aut(\A, Q)$ be a subgroup. Clearly, $W$ is a finite group. Moreover, for any $w \in W$, the induced permutation action $Y_{w}: e_a \mapsto e_{wa}$ on $\C[\A]$ commutes with the $\SL_2(\Z)$-action as 
$\bigWeilT Y_w e_a = Q(wa)e_{wa} = Y_w \bigWeilT e_a$ and 
$\bigWeilS Y_w e_a = \frac{1}{\sqrt{N}}\sum_{b \in \A} B(wa,b) e_b = \frac{1}{\sqrt{N}}\sum_{c \in \A} B(wa, wc) e_{wc} = \frac{1}{\sqrt{N}}\sum_{c \in \A} B(a, c) e_{wc} = Y_w \bigWeilS e_a$. Therefore, the projection $|W|^{-1}\sum_{w \in W} Y_{w}$ makes the $W$-invariant subspace of $\C[\A]$
\begin{equation}
\C[\A]^W := \left(\frac{1}{|W|}\sum_{w \in W} Y_{w}\right) \C[\A] = \{f \in \C[\A] : Y_w f = f,\ \forall w \in W\}
\end{equation}
an $\SL_2(\Z)$-submodule of $\C[\A]$. We denote the corresponding sub-representation of the Weil representation by 
\begin{equation}\label{eq:ourWeil}
    \ourWeil := \rhoAQ|_{\C[\A]^{W}}: \SL_2(\Z) \to \GL(\C[\A]^W).
\end{equation}

To facilitate explicit matrix computations in Section \ref{sec:main}, we choose the following natural basis for $\C[\A]^W$ corresponding to $\AW$, the set of orbits of the $W$-action on $\A$: For any $\orb \in \AW$, denote 
\begin{equation}\label{eq:hO}
 h_\orb := \sum_{a\in \orb} e_a.
\end{equation}
Then $h_{\orb} \in \C[\A]^{W}$, and $\{h_{\orb} : \orb \in \AW\}$ is a basis for $\C[\A]^{W}$.

\begin{defn}
The basis $\{h_{\orb} : \orb \in \AW\}$ is called the \emph{orbit-sum basis} for $\C[\A]^{W}$.
\end{defn}

We identify the two vector spaces $\orbspace \xrightarrow{\cong} \C[\A]^{W}$ by $\orb \mapsto h_{\orb}$. Note that the algebra structure on $\C[\A]^W$, inherited from $\C[\A]$, can be described in terms of the orbit-sum basis by 
\begin{equation}
 h_{\orb}h_{\orb'}=\sum_{\orb''} n_{\orb,\orb'}^{\orb''} h_{\orb''},\qquad
 n_{\orb,\orb'}^{\orb''}=\frac{\#\{(a,b)\in \orb \times \orb':a+b \in \orb''\}}{|\orb''|},
\end{equation}
where the sum in the first equality is taken over $\AW$.

Moreover, the matrix coefficients of $\ourWeilS$ and $\ourWeilT$ with respect to the orbit-sum basis are given as follows: Let $\{c_{\orb} \in \orb : \orb \in \AW\}$ be an arbitrary choice of representatives of the orbits. Then 
\begin{equation}\label{eq:orbit-F}
\begin{aligned}
&\ourWeilS h_\orb = \Gamma(Q)^{-1}\bigWeilS h_\orb
=\Gamma(Q)^{-1} \sum_{\orb'\in\AW} \left(\frac{1}{\sqrt N}\sum_{a \in \orb} B(a,c_{\orb'})\right) h_{\orb'},
\\
&\ourWeilT h_\orb = \bigWeilT h_{\orb}
=Q(c_\orb)h_{\orb}.
\end{aligned} 
\end{equation}
Since $W$ preserves $Q$ (and hence $B$), the right-hand sides of the above equations are independent of the choice of the $c_{\orb}$'s.
Similarly, by \eqref{eq:weil-inverse}, we have
\begin{equation}\label{eq:orbit-F-inverse}
\bigWeilS^{-1} h_\orb
= \sum_{\orb'\in\AW} \left(\frac{1}{\sqrt N}\sum_{a \in \orb} B(a,c_{\orb'})^{-1}\right) h_{\orb'}.
\end{equation}

\begin{eg}\label{eg:rootdata}
Finite quadratic modules arise naturally from root and weight lattices in Lie theory. We recall the relevant notation, following \cite[Ch.~VI, \S1]{Bourbaki}.

Let $\Phi$ be an irreducible simply-laced root system of rank $r$, with weight lattice $\X$, and Cartan matrix $C$. Normalize each root to have squared length $2$. In the fundamental-weight basis, the Gram matrix on $\X$ is $C^{-1}$. If $\ell>1$ is odd and coprime to $\det C$, and $q$ is a primitive $\ell$-th root of unity, then reduction modulo $\ell$ defines a finite quadratic module as follows. 

On $\A := \X/\ell\X$, let $(a, b) := a^{\mathsf{T}}C^{-1}b\pmod\ell$ for $a, b \in \A$ be the reduction of the bilinear form $(-, -)$ on $\X$ modulo $\ell$; here the entries of $C^{-1}$ lie in $\frac{1}{\det C}\Z$, and they are reduced modulo $\ell$ by means of the inverse of $\det C$ in $\Z/\ell\Z$. Accordingly, we set $q^{\frac{1}{\det C}} := q^d$ for the unique multiplicative inverse $d$ of $\det C$ modulo $\ell$, so that $q^{(a,b)}$ is well-defined for $a, b \in \A$. Then $(\A, Q)$ is a finite quadratic module of odd order $N = \ell^r$ with 
\begin{equation}\label{eq:rootdata-QB}
Q(a) := q^{-(a,a)} = q^{-a^{\mathsf{T}}C^{-1}a}, \qquad
B(a,b) = \frac{Q(a)Q(b)}{Q(a+b)} = q^{2(a,b)}, \qquad \forall a, b \in \A = \X/\ell\X.
\end{equation}
Indeed, $B$ is nondegenerate because both $2$ and $\det C$ are invertible modulo $\ell$, so the matrix $2C^{-1}$ is invertible over $\Z/\ell\Z$. The Weyl group $W$ preserves the lattice $\X$ and the form $(-,-)$, hence it acts on $\A$ by automorphisms preserving $Q$; this action is faithful since $\ell \ge 3$, so we may regard $W$ as a subgroup of $\Aut(\A, Q)$.

For instance, for type $A_{n}$, $\det C_{A_{n}}=n+1$ and
\begin{equation}
 Q(a)=q^{-a^{\mathsf{T}}C_{A_{n}}^{-1}a},\qquad
 (C_{A_{n}}^{-1})_{ij}=\frac{\min(i,j)(n+1-\max(i,j))}{n+1}, \qquad 
W_{A_{n}} \cong S_{n+1}.
\end{equation}
When $n=1$, we recover the running example: $\A \cong \Z/\ell\Z$, $(a,b)=ab/2$, $Q(a)=q^{-a^2/2}$, $B(a,b)=q^{ab}$. The nontrivial element in $W$ acts on $\A$ by $a\mapsto -a$, so $\AW = \{\{0\}, \{\pm 1\}, ..., \{\pm (\ell-1)/2\}\}$, and $|\AW| = \dim(\C[\A]^{W}) = (\ell+1)/2$. In this case, for $\ell=5$, order the orbits as $O_0=\{0\}$, $O_1=\{1,4\}$, $O_2=\{2,3\}$. Then 
\begin{equation}
 \ourWeilS =\frac{\Gamma(Q)^{-1}}{\sqrt5}
 \begin{pmatrix}
 1&2&2\\
 1&q+q^{-1}&q^2+q^{-2}\\
 1&q^2+q^{-2}&q+q^{-1}
 \end{pmatrix},\quad
 \ourWeilT = \operatorname{diag}(1,q^2,q^3),
\end{equation}
where $\Gamma(Q)^{-1} = \pm 1$ depending on the choice of $q$.
\end{eg}

\begin{eg}[Orbit sums for $\s_2$]\label{eg:sl2-orbits}
Throughout the running example we now fix a primitive fifth root of unity $q$. For a residue $a \in \A = \Z/5\Z$, write $O_a := W a = \{\pm a\}$ for its orbit, and $h_a=h_{O_a}$ for the three orbit sums in $\C[\A]$, so that
\[
 h_0=e_0,\qquad h_1=e_1+e_{-1},\qquad h_2=e_2+e_{-2}.
\]
Although $1$ and $-1$ lie in the same orbit, $1+1$ and $1+(-1)$ lie in different orbits. Both contributions appear in the product
\[
 h_1^2=(e_1+e_{-1})^2=2h_0+h_2.
\]
The coefficient $2$ counts the two ordered pairs in $O_1\times O_1$ with sum zero. Since $\bigWeilS^2e_a=e_{-a}$, the Fourier operator $\bigWeilS$ is its own inverse on the span of the $h_a$.
\end{eg}

\subsection{\texorpdfstring{$\SL_2(\Z)$}{}-action on the Higman ideal}\label{subsec:higman-definition}
Let $(\Hl, R)$ be a finite-dimensional quasi-triangular Hopf algebra over $\C$ with the multiplication $m: \Hl \ot \Hl \to \Hl$, the unit $1_{\Hl} \in \Hl$, the comultiplication $\Delta: \Hl \to \Hl \ot \Hl$, the counit $\eps \in \Hl^*$, the antipode $S: \Hl \to \Hl$ and the universal R-matrix $R = \sum_i a_i\otimes b_i \in \Hl \ot \Hl$. Denote $R_{21} := \sum_{i} b_i \ot a_i$. 

The \emph{Drinfeld map} is the linear map 
\begin{equation}\label{eq:Drinfeld}
J: \Hl^* \to \Hl, \quad J(f) := (f \ot \id)(R_{21}R).
\end{equation}
We call $(\Hl, R)$ \emph{factorizable} if the Drinfeld map $J$ is an isomorphism.

A left integral in $\Hl$ is an element $\Ld \in \Hl$ such that $x\Ld = \eps(x) \Ld$ for all $x \in \Hl$. A right cointegral of $\Hl$ is an element $\ld\in\Hl^*$ such that $(\ld \ot \id)\De(x) = \ld(x)1_{\Hl}$ for all $x \in \Hl$. In this paper, for any finite-dimensional Hopf algebra $\Hl$, we pick a left integral $\Ld \in \Hl$ and a right cointegral $\ld \in \Hl^*$ such that $\ld(\Ld) = 1$, which are guaranteed to exist by \cite{Swe69}. Note that if $\Hl$ is factorizable, then it is unimodular, i.e., a left integral in $\Hl$ is also a right integral.

The \emph{Radford map} is defined to be
\begin{equation}\label{eq:radford}
\phi: \Hl \to \Hl^*, \quad \phi(z)(x) := \ld(S(z)x).
\end{equation}
It is an isomorphism of $\Hl$-modules with inverse $\phi^{-1}: \Hl^* \to \Hl$, $\phi^{-1}(f) = (f \ot \id)\De(\Ld)$.

The normalization of the integrals used below relies on the following well-known fact, for which we include a proof for the reader's convenience.

\begin{lem}\label{lem:J-lambda}
Let $(\Hl, R)$ be a finite-dimensional factorizable Hopf algebra, and let $\ld \in \Hl^*$ be a nonzero right cointegral. Then $J(\ld)$ is a nonzero (two-sided) integral in $\Hl$. Consequently, there exist a left integral $\Ld \in \Hl$ and a right cointegral $\ld \in \Hl^*$ such that
\begin{equation}\label{eq:normalization}
\ld(\Ld) = 1 \quad\text{and}\quad J(\ld) = \Ld,
\end{equation}
and the pair $(\Ld, \ld)$ is unique up to a simultaneous sign.
\end{lem}
\begin{proof}
Write $M := R_{21}R = \sum M_1 \ot M_2$, so that $J(f) = \sum f(M_1)M_2$ for $f \in \Hl^*$. Since $R\Delta(x) = \Delta^{\mathrm{op}}(x)R$ for all $x \in \Hl$, we have
\begin{equation}\label{eq:M-commutes}
M\Delta(x) = \Delta(x)M \qquad\text{for all $x \in \Hl$.}
\end{equation}

We first show that $J(\ld)$ is central. Let $x \in \Hl$. Using $\sum S(x_{(1)})x_{(2)} \ot x_{(3)} = 1 \ot x$ and then \eqref{eq:M-commutes}, we get
\begin{equation*}
x J(\ld) = \sum \ld(M_1)\,xM_2 = \sum \ld\big(S(x_{(1)})x_{(2)}M_1\big)\,x_{(3)}M_2 = \sum \ld\big(S(x_{(1)})M_1x_{(2)}\big)\,M_2x_{(3)}.
\end{equation*}
Since $\Hl$ is unimodular, the right cointegral satisfies $\ld(ab) = \ld(S^2(b)a)$ for all $a, b \in \Hl$ \cite[Thm.\ 3]{Rad94}. Hence $\ld\big(S(x_{(1)})M_1x_{(2)}\big) = \ld\big(S^2(x_{(2)})S(x_{(1)})M_1\big) = \ld\big(S(x_{(1)}S(x_{(2)}))M_1\big)$, and since $\sum x_{(1)}S(x_{(2)}) \ot x_{(3)} = 1 \ot x$, we obtain
\begin{equation*}
x J(\ld) = \sum \ld\big(S(x_{(1)}S(x_{(2)}))M_1\big)\,M_2x_{(3)} = \sum \ld(M_1)\,M_2x = J(\ld)x.
\end{equation*}

Next, the axioms $(\Delta \ot \id)(R) = R_{13}R_{23}$ and $(\id \ot \Delta)(R) = R_{13}R_{12}$ of the universal $R$-matrix imply $(\Delta \ot \id)(R_{21}) = R_{32}R_{31}$, and therefore
\begin{equation*}
(\Delta \ot \id)(M) = R_{32}R_{31}R_{13}R_{23} = R_{32}M_{13}R_{23}.
\end{equation*}
Apply $\ld \ot \id \ot \id$ to both sides. On the left-hand side, the defining property $(\ld \ot \id)\Delta(x) = \ld(x)1_{\Hl}$ of the right cointegral gives $1 \ot J(\ld)$. On the right-hand side, we get $\sum_{i,j} b_ia_j \ot a_iJ(\ld)b_j$, which equals $M\cdot(1 \ot J(\ld))$ because $J(\ld)$ is central. Thus $M\cdot(1 \ot J(\ld)) = 1 \ot J(\ld)$, and applying $p \ot \id$ for $p \in \Hl^*$ yields
\begin{equation*}
J(p)J(\ld) = p(1_{\Hl})J(\ld) = \eps(J(p))J(\ld),
\end{equation*}
where the last equality follows from $(\id \ot \eps)(M) = 1_{\Hl}$. Since $J$ is surjective, we conclude that $xJ(\ld) = \eps(x)J(\ld)$ for all $x \in \Hl$, i.e., $J(\ld)$ is a left integral, hence a two-sided integral by unimodularity. It is nonzero because $J$ is injective.

For the last statement, start with any left integral $\Ld_0$ and right cointegral $\ld_0$ with $\ld_0(\Ld_0) = 1$. By the first part and the uniqueness of integrals, $J(\ld_0) = c_0\Ld_0$ for some $c_0 \in \C^\times$. For $c \in \C^\times$, the pair $(\Ld, \ld) := (c\Ld_0, c^{-1}\ld_0)$ satisfies $\ld(\Ld) = 1$ and $J(\ld) = c^{-1}c_0\Ld_0 = c^{-2}c_0\Ld$. Hence \eqref{eq:normalization} holds if and only if $c^2 = c_0$, which determines $c$ up to a sign.
\end{proof}

According to \cite{CW07} and \cite{LQ}, for any finite-dimensional factorizable Hopf algebra, the quantum Fourier transform
\begin{equation}\label{eq:qFT}
\LMS := J \circ \phi: \Hl \to \Hl
\end{equation}
is an isomorphism of $\Hl$-modules under the adjoint actions, and it restricts to an automorphism $\LMS|_{\zl}$ on the center $\zl := \zl(\Hl)$ of $\Hl$. If the integrals are normalized as in \eqref{eq:normalization}, which is possible by Lemma \ref{lem:J-lambda}, then we have
\begin{equation}\label{eq:S4-center}
(\LMS|_{\zl})^2 = S|_{\zl}, \quad\text{and}\quad (\LMS|_{\zl})^4 = \id_{\zl},
\end{equation}
see \cite[Sec.\ 4]{SZ12}. 

\begin{conv}\label{conv:normalization}
For the rest of the paper, whenever $\Hl$ is factorizable, the left integral $\Ld \in \Hl$ and the right cointegral $\ld \in \Hl^*$ are normalized as in \eqref{eq:normalization}, i.e., $\ld(\Ld) = 1$ and $J(\ld) = \Ld$. By Lemma \ref{lem:J-lambda}, such a pair $(\Ld, \ld)$ exists and is unique up to a simultaneous sign.
\end{conv}

The \emph{Drinfeld element} of  a finite-dimensional quasi-triangular Hopf algebra $(\Hl, R)$ is defined to be 
\begin{equation}
 u:= m(S\otimes\operatorname{id})(R_{21})
 =\sum_i S(b_i)a_i,
\end{equation}
which satisfies $S^2(x)=uxu^{-1}$. A \emph{ribbon element} is a central element $v\in \zl(\Hl)$ satisfying
\begin{equation}\label{eq:ribbon-definition}
 \Delta(v)(R_{21}R)=(v\otimes v),\quad 
 S(v)=v,\quad 
 \eps(v)=1.
\end{equation}
The above definition implies that if such a $v$ exists, it is invertible and satisfies $v^2=uS(u)$.
For any finite-dimensional factorizable ribbon Hopf algebra $(\Hl, R, v)$, define
\begin{equation}\label{eq:twist}
\LMT: \Hl \to \Hl, \quad \LMT(x) := vx.
\end{equation}
Then by \cite[Prop.\ 2.10]{CW07} (see also \cite[Thm.\ 1.1]{LM94}), under Convention \ref{conv:normalization}, $\LMS$ and $\LMT$ satisfy
\begin{equation}\label{eq:ST3-1}
(\LMS\LMT^{-1})^3 = \ld(v)^{-1} \cdot \LMS^2.    
\end{equation}
Since $v$ is central, $\LMT$ preserves $\zl(\Hl)$.

The proposition below follows immediately from \eqref{eq:S4-center} and \eqref{eq:ST3-1}, which are proved in \cite[Sec.\ 4]{SZ12}, \cite[Thm.\ 1.1]{LM94} and \cite[Prop.\ 2.10]{CW07}. 
We explicitly write down the statements here to set up notations for later use. Recall that in $\SL_2(\Z)$, we have $(\fs\ft)^3 = \fs^2 = \fs^{-2} = (\fs^{-1}\ft^{-1})^3$.

\begin{prop}\label{prop:LM-rep}
Let $\Hl$ be a finite-dimensional factorizable ribbon Hopf algebra. The center $\zl := \zl(\Hl)$ of $\Hl$ affords a projective representation $\LMProj$ of $\SL_2(\Z)$ by
\begin{equation}
\LMProj: \SL_2(\Z) \to \PGL(\zl), \quad 
\LMProj(\fs^{-1}) := \LMS|_{\zl}, \quad 
\LMProj(\ft) := \LMT|_{\zl}.
\end{equation}
Moreover, any pair of nonzero complex numbers $(\varpi, \vartheta) \in (\C^\times)^2$ such that 
\begin{equation}\label{eq:lifting-condition}
\varpi^4 = 1 \quad\text{and}\quad \vartheta^{-3} = \ld(v)\varpi^{-1}
\end{equation}
determines a linear representation $\LM_{\varpi, \vartheta}$ of $\SL_2(\Z)$ by
\begin{equation}
\LM_{\varpi, \vartheta}: \SL_2(\Z) \to \GL(\zl), \quad 
\LM_{\varpi, \vartheta}(\fs^{-1}) := \varpi \cdot \LMS|_{\zl}, \quad 
\LM_{\varpi, \vartheta}(\ft) := \vartheta \cdot \LMT|_{\zl},
\end{equation}
which makes the following diagram commutative:
\begin{equation}
\begin{gathered}
\xymatrix@C=5em{
& \GL(\zl) \ar@{->>}[d]\\
\SL_2(\Z) \ar[r]^-{\LMProj} \ar[ur]^-{\LM_{\varpi, \vartheta}} & \PGL(\zl)
}    
\end{gathered}
\end{equation}
We call $\LM_{\varpi, \vartheta}$  a linear lifting  of $\LMProj$. 
\end{prop}
\begin{proof}
The group $\SL_2(\Z)$ is generated by $\fs^{-1}$ and $\ft$ subject to the relations $(\fs^{-1})^4 = \id$ and $(\fs^{-1}\ft^{-1})^3 = (\fs^{-1})^2$. By \eqref{eq:S4-center} and \eqref{eq:ST3-1}, the operators $\LMS|_{\zl}$ and $\LMT|_{\zl}$ satisfy these two relations up to nonzero scalars, which gives the projective representation $\LMProj$. For the linear lifting, we have $(\varpi\LMS|_{\zl})^4 = \varpi^4\id_{\zl}$, and by \eqref{eq:ST3-1},
\begin{equation*}
\big(\varpi\LMS|_{\zl}\cdot\vartheta^{-1}\LMT^{-1}|_{\zl}\big)^3 = \varpi^3\vartheta^{-3}\ld(v)^{-1}\cdot\LMS^2|_{\zl} = \varpi\,\vartheta^{-3}\ld(v)^{-1}\cdot(\varpi\LMS|_{\zl})^2.
\end{equation*}
Hence both relations hold exactly if and only if \eqref{eq:lifting-condition} is satisfied. The commutativity of the diagram is clear.
\end{proof}

Note that $\fs$ is assigned to the inverse of the Fourier transform $\LMS$, which makes our main theorem a little more subtle than the naive expectation.

\begin{rem}\label{rem:liftings}
There are exactly $12$ pairs $(\varpi,\vartheta)$ satisfying \eqref{eq:lifting-condition}, and the corresponding linear liftings are obtained from any one of them by tensoring with the $12$ characters of $\SL_2(\Z)$. 
More explicitly, if $(\varpi_0, \vartheta_0)$ is one such pair, then all pairs are
$(\varpi_0\xi^3, \vartheta_0\xi)$, where $\xi$ runs over the twelve $12$th roots of unity.
Indeed, a character $\chi$ of $\SL_2(\Z)$ is determined by $\xi := \chi(\ft)$, and the
relation $(\fs\ft)^3 = \fs^2$ forces $\chi(\fs^{-1}) = \xi^3$ with $\xi^{12} = 1$, so that
$\chi \ot \LM_{\varpi_0, \vartheta_0} = \LM_{\varpi_0\xi^3,\, \vartheta_0\xi}$. Here, recall that every character of $\SL_2(\Z)$ factors through $\SL_2(\Z/12\Z)$ since the commutator subgroup of $\SL_2(\Z)$ is a congruence subgroup containing the kernel of the natural epimorphism $\SL_2(\Z) \to \SL_2(\Z/12\Z) $.
\end{rem}

\paragraph{Higman Ideal.} 
In this paper, we focus on a distinguished $\SL_2(\Z)$-invariant subspace of $\zl(\Hl)$ called the Higman ideal. We finish this section by briefly reviewing its definition and basic properties.

A finite-dimensional Hopf algebra $\Hl$ is naturally a left $\Hl$-module under the left adjoint action $\ad: \Hl \to \End(\Hl)$, $\ad(h)(x) := \sum h_{(1)} x S(h_{(2)})$, where $\Delta(h) = \sum h_{(1)} \ot h_{(2)}$ in Sweedler's notation; we also write $h \cdot_{\ad} x := \ad(h)(x)$. It is then straightforward to check that the $\ad$-invariant subspace of $\Hl$ is exactly the center $\zl(\Hl)$, and the subspace $\ad(\Ld)(\Hl)$ is an ideal of $\zl(\Hl)$ (see \cite[Sec.\ 2]{LQ}), where $\Ld \in \Hl$ is the (nonzero) left integral we chose at the beginning of the section.
\begin{defn}
Let $\Hl$ be a finite-dimensional Hopf algebra. The \emph{Higman ideal} of $\Hl$ is the central ideal $\zhig(\Hl) := \ad(\Ld)(\Hl)$ in $\zl(\Hl)$.
\end{defn}
The alternative description of $\zhig(\Hl)$ below provides natural connections to the $\SL_2(\Z)$-actions on $\zl(\Hl)$. Let $\Hl\dmod$ be the finite tensor category of $\Hl$-modules, whose complexified Grothendieck ring is denoted by $\sfR(\Hl) := K_0(\Hl\dmod) \ot_{\Z} \C$. The subspace of $\sfR(\Hl)$ spanned by projective modules is denoted by 
\begin{equation}\label{eq:proj-mod}
\sfP(\Hl) := \operatorname{span}_{\C}\{[P] : P \in \Hl\dmod \text{ is projective}\} \subset \sfR(\Hl).
\end{equation}
Denote the character of an $\Hl$-module $V \in \Hl\dmod$ by $\ch_V(h) := \Tr_{V}(h)$ for all $h \in \Hl$. If $\Hl$ is factorizable ribbon, then the grouplike element $g:= uv^{-1}$ is a \emph{pivot element} that implements the square of the antipode, i.e., $S^2(h) = ghg^{-1}$ for all $h \in \Hl$. The associated \emph{quantum character} of an $\Hl$-module $V$ is defined to be 
\begin{equation}
 \qch_V: \Hl \to \C\,,\quad h \mapsto \Tr_V(g^{-1}h),
\end{equation}
which extends by linearity to a $\C$-algebra homomorphism $\qch: \sfR(\Hl) \to \Hl^*$, $x \mapsto \qch_x$, where $\Hl^*$ is equipped with the convolution product. The map $\qch$ is injective, since the characters of pairwise non-isomorphic simple modules are linearly independent and $g$ is invertible. According to \cite[Thm.\ 2.8]{CW}, we have 
\begin{equation}\label{eq:zhig-via-qch}
\zhig(\Hl) = \phi^{-1}(\qch(\sfP(\Hl))) = \operatorname{span}_{\C}\{\phi^{-1}(\qch_{P}): P \in \Hl\dmod \text{ is projective}\}.
\end{equation}
By \cite[Thm.\ 3.8]{CW} (see also \cite[Thm.\ 2.30]{LQ}), $\zhig(\Hl)$ is invariant under $\LMS$ and $\LMT$, hence it is stable under the $\SL_2(\Z)$-actions in the above discussions. It is worth mentioning that the categorical generalization of this fact is provided in \cite[Thm.\ 1.4]{GR20}.

\begin{defn}
Let $\Hl$ be a finite-dimensional factorizable ribbon Hopf algebra. We denote the restriction of $\LMProj$ to $\zhig := \zhig(\Hl)$ by 
\begin{equation}
\HigProj: \SL_2(\Z) \to \PGL(\zhig), \quad 
\HigProj(\fs^{-1}) := \LMS|_{\zhig}, \quad 
\HigProj(\ft) := \LMT|_{\zhig}.
\end{equation}    
For any pair of nonzero complex numbers $(\varpi, \vartheta)$ such that $\varpi^4 = 1$ and $\vartheta^{-3} = \ld(v)\varpi^{-1}$, we denote by 
\begin{equation}
\HigRep_{\varpi, \vartheta}: \SL_2(\Z) \to \GL(\zhig), \quad 
\HigRep_{\varpi, \vartheta}(\fs^{-1}) := \varpi \cdot \LMS|_{\zhig}, \quad 
\HigRep_{\varpi, \vartheta}(\ft) := \vartheta \cdot \LMT|_{\zhig}
\end{equation}
the associated linear lifting of $\HigProj$.
\end{defn}

The purpose of this paper is to establish, for small quantum groups of ADE types at certain odd roots of unity, a relationship between the $\SL_2(\Z)$ representations $\HigProj$ and $\HigRep_{\varpi, \vartheta}$, and the Weil representation associated to the corresponding root system data (see Example \ref{eg:rootdata}). In order to state our main theorem in exact terms, we need to set up conventions for small quantum groups at roots of unity.

\section{Background on quantum groups}\label{sec:quantum}
\subsection{Conventions}\label{subsec:convention}
Let $\g$ be a simply-laced complex simple Lie algebra of rank $r$. 
Let $\Phi$ be a root system for $\g$ with simple roots $\alpha_1, \dots, \alpha_r$, and $\Phi_{+}$ be the set of positive roots. 
The Cartan pairing is denoted by $(\mbox{-},\mbox{-})$, and the Cartan matrix $C_\g$ has entries $c_{ij}=(\alpha_i,\alpha_j)$. 
Let $\Y$ be the root lattice and $\X$ be the weight lattice generated by the fundamental weights $\omega_1, \dots, \omega_r$. 
We denote by $\X^\vee$, $\Y^\vee$ the lattices of coweights and coroots. 
The pairing between $\X, \X^\vee$ is denoted by the angled bracket $\langle \mbox{-},\mbox{-} \rangle: \X\times \X^\vee \to \Q $. 
In particular, $\langle \omega_i, \alpha_j^\vee \rangle = \delta_{i,j}$.
Denote by $\X_+$ the set of integral dominant weights, i.e., those weights $\lambda \in \X$ satisfying $\langle \lambda, \alpha_i^\vee \rangle\geq 0$ for all simple roots $\alpha_i$. 
Finally, denote the Weyl group by $W$ and let $\rho=\frac12\sum_{\alpha\in\Phi_+}\alpha$.

Denote by $\Ul_v(\g)$ the Drinfeld-Jimbo quantum enveloping algebra over $\Q(v)$. As an algebra, it is generated by the Chevalley generators $\{E_{\alpha_i}, F_{\alpha_i}, K_{\alpha_i}^{\pm1}\}$ subject to certain relations \cite[Chapter 3]{Lus93}.
Abbreviate $E_i=E_{\alpha_i}$, $F_i=F_{\alpha_i}$ and $K_i=K_{\alpha_i}$. We normalize the Chevalley generators to satisfy
\begin{equation}
 K_iE_jK_i^{-1}=v^{c_{ij}}E_j,\qquad
 K_iF_jK_i^{-1}=v^{-c_{ij}}F_j,\qquad
 [E_i,F_j]=\delta_{i,j}\frac{K_i-K_i^{-1}}{v-v^{-1}}.
\end{equation}
Lusztig's integral form $\Ul_{\Z[v^{\pm 1}]}(\g)$ sits inside $\Ul_v(\g)$ as a $\Z[v,v^{-1}]$ lattice.

The algebra $\Ul_v(\g)$ is a Hopf algebra, whose coproduct, counit, and antipode $S$ are
\begin{subequations}\label{eq:hopf}
\begin{align}
 \Delta(K_i)&=K_i\otimes K_i,&
 \eps(K_i)&=1,& S(K_i)&=K_i^{-1},\label{eq:hopf-K}\\
 \Delta(E_i)&=E_i\otimes K_i+1\otimes E_i,&
 \eps(E_i)&=0,& S(E_i)&=-E_iK_i^{-1},\label{eq:hopf-E}\\
 \Delta(F_i)&=F_i\otimes1+K_i^{-1}\otimes F_i,&
 \eps(F_i)&=0,& S(F_i)&=-K_iF_i.\label{eq:hopf-F}
\end{align}
\end{subequations}

For the rest of this paper, we impose the assumptions
\begin{equation}\label{eq:assumptions}
 \ell>\coxeter,\qquad\ell\text{ odd},\qquad\gcd(\ell,\det C_\g)=1,
\end{equation}
where $\coxeter$ is the Coxeter number of $\g$. Fix $q$ to be a primitive $\ell$th root of unity in $\C$.

Denote by $\Ul_q(\g)$ the base-change of $\Ul_{\Z[v^{\pm 1}]}(\g)$ to $\C$, with $v$ specialized at $q$ and modding out the central ideal generated by $K_i^\ell-1$ for all $i$. 
The latter condition is imposed as we will only consider \emph{Type I} representations, i.e., those modules on which $K_i^\ell$ acts by 1, in this paper. 
The specialized Hopf algebra $\Ul_q(\g)$ over $\C$ is usually known as the \emph{big quantum group} at $q$. 
It contains the divided power elements $E_i^{(n)}$, $F_i^{(n)}$, base-changed from those in $\Ul_{\Z[v^{\pm 1}]}(\g)$. 
Then $\Ul_q(\g)$ is generated over $\C$ by $\{ E_{i}, F_{i}, E_{i}^{(\ell)}, F_{i}^{(\ell)} \}$, where $i$ indexes simple roots $\alpha_i$ of $\g$, along with some additional elements of the Cartan subalgebra containing $K_j^{\pm 1}, j = 1, \ldots, r$ (see e.g. \cite{Lus90}).  
The \emph{small quantum group} $\ul_q(\g)$ is the Hopf subalgebra generated by $E_i,F_i,K_i$ (see \cite{Lus90, LusQGrootof1, Lus93}).

For any $\beta =\sum_{i} n_i\alpha_i\in \Y$, we write
\begin{equation}\label{eq:multi-index-K}
    K_\beta:=\prod_{i} K_{\alpha_i}^{n_i} = \prod_{i} K_i^{n_i}.
\end{equation}
We also adopt the same multi-index notation as in \cite{Lyu}: A reduced expression of the longest element $w_0 \in W$ determines a total ordering $\beta_1 < \cdots < \beta_{I}$ of $\Phi_{+}$, where $I = |\Phi_{+}|$. This enables one to attach, to each $\alpha \in \Phi_{+}$, elements $E_{\alpha}$ and $F_{\alpha}$ in $\Ul_{q}(\g)$ using Lusztig's braid-group automorphisms (for details, see \cite[Sec.\ 1]{Lyu}). Then, for each $\mathbf{m} = (m_1, \dots, m_I) \in \N^I$, we set
\begin{equation}\label{eq:multi-index-EF}
E_{\mathbf{m}} := E_{\beta_1}^{m_1} \cdots E_{\beta_{I}}^{m_I} 
\quad\text{and}\quad
F_{\mathbf{m}} := F_{\beta_1}^{m_1} \cdots F_{\beta_{I}}^{m_I}, 
\end{equation}
where $\N = \Z_{\ge 0}$.

Let $\A:=\X/\ell \X$. Then by assumption \eqref{eq:assumptions}, we have $\A \cong \Y/\ell \Y$
as $[\X:\Y]=\mathrm{det}(C_\g)$ is invertible modulo $\ell$. Note that for any $\xi \in \A \cong \Y/\ell\Y$ and any lift $\tilde\xi \in \Y$ of $\xi$, the element $K_{\xi} := K_{\tilde\xi} \in \ul_{q}(\g)$ is independent of the choice of the lift $\tilde\xi$ (see \eqref{eq:multi-index-K}). 
% In particular, $K_{\mu+\nu}=K_\mu K_\nu$ and $K_\mu E_iK_\mu^{-1}=q^{(\mu,\alpha_i)}E_i$.
Then the small quantum group $\ul_q(\g)$ has the following PBW basis:
\begin{equation}
    \{E_{\mathbf{m}}K_{\xi}F_{\mathbf{n}} : \mathbf{m}, \mathbf{n} \in \{0, \dots, \ell-1\}^{I}, \xi \in \A\}
\end{equation}
where $I = |\Phi_{+}|$.

The Hopf algebra structure of $\ul_{q}(\g)$ is inherited from that of $\Ul_{q}(\g)$. In particular, by \eqref{eq:hopf}, the square of the antipode is determined by
\begin{equation}
 S^2(E_i)=K_iE_iK_i^{-1}=q^2E_i,\qquad
 S^2(F_i)=K_iF_iK_i^{-1}=q^{-2}F_i,\qquad
 S^2(K_i)=K_i.
\end{equation}
Recall that $\rho = \frac12\sum_{\alpha\in\Phi_+}\alpha$. It is not hard to show that 
\begin{equation}\label{eq:pivot}
 g:=K_{2\rho}
\end{equation}
is the only grouplike element in $\ul_{q}(\g)$ satisfying $S^2(h) = ghg^{-1}$ for all $h \in \ul_{q}(\g)$. In other words, $g = K_{2\rho}$ is the only pivot element in $\ul_{q}(\g)$.

To simplify notation, for the rest of the paper, we write
\begin{equation}
\ul:=\ul_q(\g), 
\quad
\Ul:=\Ul_q(\g).
\end{equation}
Modules over $\Ul$ will be labeled with a subscript $q$ (e.g., a Weyl module $\Delta_q(\lambda)$ for some $\lambda\in \X_+$), while modules over $\ul$ will drop the subscript $q$ (e.g., $\Delta(\lambda):=\Delta_q(\lambda)|_{\ul}$).

% \paragraph{$R$-matrix and the ribbon element.}
It is well-known that $\ul$ is quasi-triangular \cite{Ros93, Lyu}. For the computations later in this paper, we need a specific form of the universal $R$-matrix of $\ul$. 
We also refer the reader to Appendix \ref{app:integral-normalization} for our choice of convention.

Let $N := |\A| = |\X/\ell\X| = \ell^r$. For $a\in \A$, define the corresponding weight projector
\begin{equation}\label{eq:torus-idempotent}
    \1_a := \frac{1}{N}\sum_{b\in \A}q^{-(a, b)}K_b. 
\end{equation}
Here $(\mbox{-},\mbox{-})$ is the bilinear form on $\A$ from Example \ref{eg:rootdata}. Note that for $b \in \A$ and any weight vector $w_\eta$ of weight $\eta \in \X$ in a Type I module, we have $K_b(w_\eta) = q^{(b, \ol\eta)}w_\eta$, where $\ol\eta \in \A$ denotes the residue class of $\eta$. By the orthogonality of characters of $\A$, the elements $\{\1_a : a \in \A\}$ are pairwise orthogonal idempotents in $\ul$ summing to $1$, and $K_b \1_a = q^{(a,b)}\1_a$ for all $a, b \in \A$. 
The weight projectors implement the weight decompositions of $\ul$-modules, i.e., for any $V \in \ul\dmod$, write $V_a := \1_a V$, then $V = \bigoplus_{a \in \A} V_{a}$ is the weight decomposition of $V$ as a $\ul$-module. 
Moreover, if $V = \widetilde{V}|_{\ul}$ for some finite-dimensional $\Ul$-module $\widetilde{V}$ of Type I, then the weight decomposition of $V$ is compatible with that of $\widetilde{V}$ in the following sense. 
Let $\widetilde{V} = \bigoplus_{\eta \in \X} \widetilde{V}_{\eta}$ be the weight decomposition of $\widetilde{V}$. 
For any $a \in \A$ and any $w_\eta \in \widetilde{V}_{\eta}$,
\begin{equation}
\1_a(w_{\eta}) = \frac{1}{N}\sum_{b \in \A} q^{-(a, b)} K_{b}(w_{\eta}) = \frac{1}{N}\sum_{b \in \A} q^{(b, \ol{\eta}-a)} \cdot w_{\eta} = \delta_{\ol{\eta}, a} w_{\eta}.
\end{equation}
Hence, we have 
\begin{equation}\label{eq:u-mod-wt-decomp}
V_a = \1_a V = \bigoplus_{\bar\ld = a} \widetilde{V}_{\ld} \quad\text{and}\quad 
V = \bigoplus_{a \in \A} V_a = \bigoplus_{a \in \A}\left(\bigoplus_{\bar\ld = a} \widetilde{V}_\ld\right).
\end{equation}
This fact will be used later.

Recall our multi-index convention \eqref{eq:multi-index-EF}.

\begin{lem}\label{lem:R-triangular}
The universal $R$-matrix $R$ of $\ul$ is of the form
\begin{equation}\label{eq:our-R} 
R = R_{0}\Theta, 
\quad\text{where}\quad
R_0=\sum_{\xi,\zeta\in \A}q^{(\xi,\zeta)} \1_\xi \otimes \1_\zeta
\quad\text{and}\quad
\Theta=\sum_{\mathbf m \in \{0, \dots, \ell-1\}^{I}} c_{\mathbf m}E_{\mathbf m}\otimes F_{\mathbf m}
\end{equation}
for some $c_{\mathbf{m}} \in \C$ with $c_{\mathbf{0}} = 1$. 
\end{lem}

\begin{proof}
For the coproduct \eqref{eq:hopf}, the universal $R$-matrix of $\ul$ is of the form $R = R_0\Theta$ with $\Theta$ as in \eqref{eq:our-R}; see \cite[Sec.\ 2.1]{DRGP20} (compare also \cite[Sec.\ 3]{LacCenter}). Note that Lyubashenko \cite[(A.2.1)]{Lyu} works with the coproduct $\Delta_L$ determined by $\Delta(x) = R_0\Delta_L(x)R_0^{-1}$, for which the universal $R$-matrix is $\Theta R_0$; twisting by the symmetric element $R_0$ turns it into $(R_0)_{21}\cdot\Theta R_0\cdot R_0^{-1} = R_0\Theta$. The formulas in loc.\ cit.\ are stated for a particular primitive root of unity, but they are defined over $\mathbb{Q}(q)$, hence hold for every $q$ as in \eqref{eq:assumptions}. In loc.\ cit., the $R_0$-term is given by a sum over $\Y/(\Y \cap \ell\X)$, which equals $\A$ by \eqref{eq:assumptions}:
\begin{equation}
R_0=\frac1N\sum_{\kappa,\tau\in\A}
q^{-(\kappa,\tau)}K_\kappa\otimes K_\tau.
\end{equation} 
By the orthogonality of characters of $\A$, $\sum_{\xi\in\A}q^{(\xi,\zeta-\kappa)}
 =N\delta_{\zeta,\kappa}$. Hence, by the definition of $\1_\xi$, we have 
\begin{equation}\begin{aligned}
 \sum_{\xi,\zeta\in\A}q^{(\xi,\zeta)} \1_\xi\otimes \1_\zeta
 &=
 \frac1{N^2}\sum_{\kappa,\tau\in\A}
 \left(\sum_{\xi,\zeta\in\A}
 q^{(\xi,\zeta)-(\kappa,\xi)-(\tau,\zeta)}\right)
 K_\kappa\otimes K_\tau\\
 &=
 \frac1N\sum_{\kappa,\tau\in\A}
 q^{-(\kappa,\tau)}K_\kappa\otimes K_\tau
 =R_0.
\end{aligned}\end{equation}
Finally, $c_{\mathbf{0}} = 1$ follows from the exact expression of the coefficients $c_{\mathbf{m}}$ in terms of $q$ in \cite[Sec.\ 2.1]{DRGP20} (see also Appendix \ref{app:integral-normalization}). 
\end{proof}

We will repeatedly use the following consequence of Lemma \ref{lem:R-triangular}. Recall that $\ul$ is graded by the root lattice $\Y$, with $\deg E_{\beta} = \beta$, $\deg F_{\beta} = -\beta$ for $\beta \in \Phi_+$, and $\deg K_i = 0$. For $\bfm = (m_1, \dots, m_I)$, write $|\bfm| := \sum_{i} m_i\beta_i \in \Y$, so that $\deg E_{\bfm} = |\bfm| = -\deg F_{\bfm}$ and
\begin{equation}\label{eq:K-commutes}
K_b E_{\bfm} = q^{(b, |\bfm|)}E_{\bfm}K_b, \qquad K_b F_{\bfm} = q^{-(b, |\bfm|)}F_{\bfm}K_b \qquad\text{for all $b \in \A$.}
\end{equation}
Since $R_{21} = \sum_{\xi,\zeta,\bfm} q^{(\xi,\zeta)}c_{\bfm}\,\1_\zeta F_{\bfm} \ot \1_\xi E_{\bfm}$, expanding the weight projectors in terms of the $K_b$'s and using \eqref{eq:K-commutes}, we can write
\begin{equation}\label{eq:monodromy-form}
R_{21}R = \sum_{\star} \gamma_{\star} \cdot K_{a}F_{\bfm}E_{\bfn} \otimes E_{\bfm}F_{\bfn}K_{b}
\end{equation}
for some $\gamma_{\star} \in \C$, where for simplicity we use $\star$ to denote the tuple consisting of the multi-indices $\bfm, \bfn \in \{0, \dots, \ell-1\}^I$ and $a, b \in \A$. Moreover, the terms in \eqref{eq:monodromy-form} with $\bfm = \bfn = \mathbf{0}$ add up to $(R_0)_{21}R_0$ because $c_{\mathbf{0}} = 1$.

The pivot $g = K_{2\rho}$ and the Drinfeld element $u = m(S \ot \id)(R_{21})$ determine the ribbon element $v \in \zl(\ul)$ by
\begin{equation}\label{eq:ribbon-pivot}
 v=ug^{-1}=uK_{-2\rho},
\end{equation}
so that $g=uv^{-1}$ (see \cite[Def.\ 2.29]{LQ}). In particular, $\ul$ is a finite-dimensional factorizable ribbon Hopf algebra under the assumptions \eqref{eq:assumptions} (see \cite{Lyu, LQ}), and the constructions of Section \ref{subsec:higman-definition} apply to $\Hl = \ul$. 

For later use, we record the action of $v$ on simple modules. Let $L$ be a simple $\ul$-module with a highest weight vector $v_\mu$ of weight $\mu \in \X$, i.e., $E_\beta v_\mu = 0$ for all $\beta \in \Phi_+$ and $\1_{a}v_\mu = \delta_{a, \ol\mu}v_\mu$ for all $a \in \A$. By Lemma \ref{lem:R-triangular}, $u = \sum_{\xi,\zeta,\bfm}q^{(\xi,\zeta)}c_{\bfm}S(F_{\bfm})S(\1_\zeta)\1_\xi E_{\bfm}$, and only the terms with $\bfm = \mathbf{0}$ act nontrivially on $v_\mu$. Since $S(\1_\zeta) = \1_{-\zeta}$, we get $u(v_\mu) = q^{-(\mu,\mu)}v_\mu$, and consequently, as $v$ is central,
\begin{equation}\label{eq:v-on-simple}
 v|_{L}=q^{-(\mu,\mu)}\cdot q^{-(2\rho, \mu)}\id_{L} = q^{-(\mu,\mu+2\rho)}\id_{L}.
\end{equation}

\subsection{Linkage and block representatives}\label{subsec:linkage}

The finite-dimensional Type I simple modules of $\Ul = \Ul_{q}(\g)$ are parametrized by dominant weights $\nu \in \X_{+}$, and they are denoted by $L_q(\nu)$. 
We denote the corresponding Weyl module by $\De_{q}(\nu)$. 
Let
\begin{equation}\label{eq:X-ell}
 \X_\ell := \{\mu\in\X_+:0\le\langle\mu,\alpha_i^\vee\rangle<\ell
 \text{ for every simple root }\alpha_i\}.
\end{equation}
Then the simple modules of $\ul = \ul_{q}(\g)$ are parametrized by $\X_\ell$ and are given by \begin{equation}\label{eq:L-mu}
L(\mu) := L_q(\mu)|_{\ul}\quad\text{for $\mu \in \X_{\ell}$,}
\end{equation}
see \cite[Prop.\ 5.11 and Sec.\ 6.6]{Lus90}. For each $\mu\in\X_{\ell}$, we denote the restriction of the Weyl module $\De_q(\mu)$ to $\ul$ by $\De(\mu) := \De_q(\mu)|_{\ul}$. 

Of particular importance is the irreducible highest weight $\Ul$-module 
\begin{equation}
\St_q := L_q((\ell-1)\rho) \cong \Delta_{q}((\ell-1)\rho),
\end{equation}
usually referred to as the \emph{Steinberg module} of $\Ul$. We will denote the restriction of $\St_{q}$ to $\ul$ by
\begin{equation}\label{eq:st-def}
\mathrm{St}:=\mathrm{St}_q\big|_{\ul} = L_q((\ell-1)\rho)\big|_{\ul}= L((\ell-1)\rho),
\end{equation}
and we will call $\St$ the Steinberg module of $\ul$. It is well-known that up to isomorphism, $\St$ is the unique simple projective $\ul$-module and that $\dim\St=\ell^{|\Phi_+|}$. 

Denote by
\begin{equation}\label{eq:Grothendieck-ring}
\mathsf{R}=K_0(\ul\text{-mod})\otimes\C, \qquad \mathsf{S}=K_0(\Ul\text{-mod})\otimes\C
\end{equation}
the complexified Grothendieck rings of $\ul$ and the big quantum group $\Ul$ respectively, where $\Ul\text{-mod}$ stands for the category of finite-dimensional $\Ul$-modules of Type I; thus $\sfR = \sfR(\ul)$ in the notation of Section \ref{subsec:higman-definition}. The image of any finite-dimensional $\ul$-module $V$ in $\mathsf{R}$ will be denoted $[V]$. Then 
\begin{equation}
\sfS = \operatorname{span}_{\C}\{[\Delta_{q}(\mu)] : \mu \in \X_{+}\}
\quad\text{and}\quad
\sfR = \operatorname{span}_{\C}\{[L(\mu)] : \mu \in \X_{\ell}\}.
\end{equation}
For a simple $\ul$-module $L$, $\operatorname{mult}_L([V])$, the composition multiplicity of $L$ in $V$, extends by linearity to a functional
\begin{equation}
    \operatorname{mult}_L:\mathsf R\to\C.
\end{equation} 
The same notation is also adopted for $\Ul$-modules and $\mathsf S$. Note that since $R$ in Lemma \ref{lem:R-triangular} is a universal $R$-matrix for both $\ul$ and $\Ul$ (see \cite[Thm.\ A.1.6]{Lyu}, and the proof of Lemma \ref{lem:R-triangular} for the passage from the coproduct used there to ours), the categories $\ul\text{-mod}$ and $\Ul\text{-mod}$ are both braided. In particular, both $\sfR$ and $\sfS$ are commutative $\C$-algebras.

A natural way to parametrize elements in $\sfS$ is given by the action of the Weyl group $W$ on $\X$. For any $\mu \in\X$, let $e^{\mu}$ be the corresponding basis vector of $\C[\X]$. By \cite[Sec.\ 1]{Lac}, we have a ring isomorphism
\begin{equation}\label{eq:S-CXW}
\sfS \xrightarrow{\cong} \C[\X]^{W}, \quad [\widetilde{V}]_{\sfS} \mapsto \chi_{\widetilde{V}} := \sum_{\ld \in \X} \dim(\widetilde{V}_{\ld}) e^{\ld}
\end{equation}
for any $\widetilde{V} \in \Ul\dmod$, where $\chi_{\widetilde{V}}$ is usually referred to as the formal character of $\widetilde{V}$. In particular, for $\mu \in \X_{+}$, the image of the Weyl module $\Delta_q(\mu)$ under this identification is the Weyl character $\chi_{\mu} := \chi_{\Delta_q(\mu)}$. 

\begin{eg}[Characters for $\s_2$]\label{eg:sl2-characters}
Identify $n\omega$ with $n$, where $\omega=\rho$ is the fundamental weight, and put $z=e^\omega$. The weights of $\Delta_q(n)$ give
\[
 \chi_n(z)=z^n+z^{n-2}+\cdots+z^{-n}.
\]
For $0\le n\le4$, $\Delta_q(n)=L_q(n)$. Put $K=K_\alpha$. Since $g=K$, the quantum character of $L(n)$ satisfies
\[
 \qch_{L(n)}(K^j)=\Tr_{L(n)}(K^{j-1})=\chi_n(q^{j-1}).
\]
For $\St=L(4)$ the weights $4,2,0,-2,-4$ represent every residue modulo $5$ once. Thus $\qch_{\St}(1)=0$ whereas $\qch_{\St}(K)=\dim \St=5$.
\end{eg}

\paragraph{Block decomposition.}
Similar to the fact that $\sfS$ can be described using the action of $W$ on $\X$, the block decomposition of $\sfR$ can be obtained by considering the dot action of the extended affine Weyl group on $\X$. 
This further enables us to parametrize the blocks of $\sfR$ by the $W$-orbits in $\A = \X/\ell\X$, which is crucial to the statement and the proof of our main results in Section \ref{sec:main}. As before, for $\nu \in \X$, we denote by $\bar\nu \in \A = \X/\ell\X$ its residue class.

The \emph{affine Weyl group} and \emph{extended affine Weyl group} are semidirect products of the Weyl group $W$ with translations by $\ell\Y$ and $\ell\X$ respectively:
\begin{equation}\label{eq:affine-groups}
 W_{\ell,\mathrm{aff}}=\ell\Y\rtimes W
 \ \subseteq\ W_{\ell,\mathrm{ext}}=\ell\X\rtimes W.
\end{equation}
Writing $t_{\ell\xi}w$ for an element of $W_{\ell,\mathrm{ext}}$ with $\xi \in \X$ and $w \in W$, the ordinary and dot actions of $\Wext$ on $\X$ are
\begin{equation}\label{eq:W-ell}
 (t_{\ell\xi}w)(\nu)=w\nu+\ell\xi,
 \qquad
 (t_{\ell\xi}w)\mathbin{\cdot}\nu
 =w(\nu+\rho)-\rho+\ell\xi.
\end{equation}
It is not hard to verify that reduction to $\A=\X/\ell\X$ identifies the ordinary orbit set with $\AW$, which also identifies with the dot action orbit when one takes the shift by $\rho$ into account:
\begin{equation}\label{eq:extended-orbit-identification}
 \begin{aligned}
 W_{\ell,\mathrm{ext}}\backslash\X&\xrightarrow{\ \sim\ }\AW,
 & [\nu]&\longmapsto W\bar\nu,\\
 (W_{\ell,\mathrm{ext}},\mathbin{\cdot})\backslash\X&\xrightarrow{\ \sim\ }\AW,
 & [\nu]_{\cdot}&\longmapsto \Om_\nu:=W\overline{\nu+\rho},
 \end{aligned}
\end{equation}
where the second identification follows from the simple fact that $\mu+\rho=w(\nu+\rho)+\ell\xi$ for some $w\in W$ and $\xi\in\X$ if and only if $\mu\in W_{\ell,\mathrm{ext}}\mathbin{\cdot}\nu$. 
In other words,
\begin{equation}\label{eq:extended-dot-equivalence}
 \mu\in W_{\ell,\mathrm{ext}}\mathbin{\cdot}\nu
 \ \ \textrm{if and only if}\ \ \Om_\mu=\Om_\nu.
\end{equation}
For $\Om\in\AW$, define the subspace of $\sfR$ \emph{supported in $\Om$} to be
\begin{equation}\label{eq:supp}
\mathsf R_\Om := \operatorname{span}_{\C} \{[L(\mu)]:\mu\in\X_\ell,\ \Om_\mu=\Om\}.
\end{equation}

\begin{lem}\label{lem:small-block-linkage}
For $\mu,\nu\in\X_\ell$, the following three conditions are equivalent:
\begin{enumerate}
\item[(1)] $L(\mu)$, $L(\nu)$ are in the same block;
\item[(2)] $\mu\in W_{\ell,\mathrm{ext}}\mathbin{\cdot}\nu$;
\item[(3)] $\Om_\mu=\Om_\nu$.
\end{enumerate}
Consequently, $\mathsf R=\bigoplus_{\Om\in\AW}\mathsf R_\Om$ is the block decomposition of the Grothendieck ring into $\C$-subspaces.   
\end{lem}
\begin{proof}
See \cite[Prop.\ 2.7]{Lac}. 
\end{proof}

\begin{eg}[The three blocks for $\s_2$]\label{eg:sl2-blocks}
The block of $L(n)$ is determined by the orbit of $n+1$ modulo $5$, that is, $\Om_n = O_{n+1}$ in the notation of \eqref{eq:extended-orbit-identification} and Example \ref{eg:sl2-orbits}. Grouping the five simples by this shifted residue gives
\[
 \begin{array}{c|c|c|c}
  \text{Orbit}& O_0=\{0\}& O_1=\{\pm1\}& O_2=\{\pm2\}\\ \hline
  \text{Simple modules}&L(4)=\St&L(0),\,L(3)&L(1),\,L(2)
 \end{array}
\]
For instance, $0$ and $3$ are linked by the extended dot action since $3+1\equiv-(0+1)\pmod5$. They lie in distinct affine dot orbits, where the congruence is modulo $10$.
\end{eg}

\paragraph{The linkage principle.}
One of the consequences of the linkage principle for $\Ul$ is that 
\begin{equation}\label{eq:big-character-linkage}
\textrm{if} \ \  \operatorname{mult}_{L_q(\eta)}([\Delta_q(\nu)])\ne0,
 \ \  \textrm{then} \ \
 \eta\in W_{\ell,\mathrm{aff}}\mathbin{\cdot}\nu
\end{equation}
for any dominant weights $\eta, \nu\in\X_+$. We refer the reader to \cite[\S8]{APW} and \cite[\S4]{AndLink} for more details.

To apply \eqref{eq:big-character-linkage} to $\ul = \ul_q(\g)$, we recall the \emph{quantum Frobenius map} defined by Lusztig \cite[Thm\ 8.10]{LusQGrootof1}. It is the surjective Hopf algebra homomorphism
\begin{equation}\label{eq:qFr}
\mathrm{Fr}:\Ul_q(\g)\to U(\g)
\end{equation} 
characterized by
$E_i^{(\ell)}\mapsto e_i$, $F_i^{(\ell)}\mapsto f_i$,
$E_i,F_i\mapsto0$, and $K_i\mapsto1$.
Denote by $(\ul_{\operatorname{aug}})$ the two-sided ideal in $\Ul_q(\g)$ generated by the augmentation ideal $\ul_{\operatorname{aug}} := \ker(\eps|_{\ul})$, which equals the kernel of $\mathrm{Fr}$ \cite[\S8.16]{LusQGrootof1}. 
Then the following sequence of vector spaces is exact:
\begin{equation}\label{eq:quantumFrob}
 0\lra(\ul_{\operatorname{aug}})\lra\Ul_q(\g)
 \stackrel{\mathrm{Fr}}{\lra} U(\g)\lra 0.
\end{equation}

For any $\eta\in\X_+$, write $\eta=\eta_0+\ell\eta_1$ with $\eta_0\in\X_\ell$ and $\eta_1\in\X_+$. The Lusztig tensor product theorem \cite[Thm.\ 7.4 and Prop.\ 7.5(b)]{Lus89} gives
\begin{equation}\label{eq:restriction-frobenius-1}
 L_q(\eta) \cong L_q(\eta_0)\otimes\operatorname{Fr}^*L_{1}(\eta_1),
\end{equation}
where $\operatorname{Fr}^*L_1(\eta_1)$ is the pullback of the classical $U(\g)$-module of highest weight $\eta_1$ along $\operatorname{Fr}$. By definition, $\ul$ acts trivially on $\operatorname{Fr}^*L_{1}(\eta_1)|_{\ul}$, i.e., $\operatorname{Fr}^*L_{1}(\eta_1)|_{\ul} \cong \C^{\oplus\dim L_{1}(\eta_1)}$. Thus, by restriction, \eqref{eq:restriction-frobenius-1} yields an isomorphism of $\ul$-modules (recall that the notation in \eqref{eq:L-mu} is reserved for elements in $\X_{\ell}$):
\begin{equation}\label{eq:restriction-frobenius-2}
 L_q(\eta)|_{\ul} \cong (L_q(\eta_0)|_{\ul})^{\oplus\dim L_{1}(\eta_1)} = L(\eta_0)^{\oplus\dim L_{1}(\eta_1)}.
\end{equation}
More generally, the restriction functor from $\Ul\dmod$ to $\ul\dmod$ is exact and monoidal, and hence induces a ring homomorphism
\begin{equation}\label{eq:character-restriction}
r:\mathsf{S} \longrightarrow\mathsf{R}, \quad [V]_{\sfS} \mapsto [V|_{\ul}] \quad \text{for $V \in \Ul\dmod$,}
\end{equation}
where $[V]_{\sfS}$ stands for the image of $V \in \Ul\dmod$ in $\sfS$. The homomorphism $r$ is surjective: by \eqref{eq:L-mu}, $r([L_q(\mu)]_{\sfS}) = [L(\mu)]$ for all $\mu \in \X_\ell$, and these classes form a basis of $\sfR$.
For instance, for any dominant $\eta \in \X_+$, the isomorphism \eqref{eq:restriction-frobenius-2} implies that
\begin{equation}\label{eq:restriction-frobenius-3} 
r([L_q(\eta)]_{\sfS}) = [L_q(\eta)|_{\ul}] = \dim L_{1}(\eta_1)[L(\eta_0)].
\end{equation}
Moreover, under the identification \eqref{eq:S-CXW}, we have 
\begin{equation}
r(\chi_\nu)=[\Delta_q(\nu)|_{\ul}]
\end{equation}
for $\nu\in\X_+$, and in particular,
\begin{equation}\label{eq:St-as-r-value}
r(\chi_{(\ell-1)\rho}) = [\St] \in \sfR.
\end{equation}

The Weyl character formula enables us to extend $\chi_{\xi}$ to non-dominant weights. More precisely, for any $\xi\in \X$, let 
\begin{equation}\label{eq:virtual-Weyl-character}
A_\xi := \sum_{w\in W}\operatorname{sgn}(w)e^{w\xi}\quad \textrm{and} \quad \chi_\xi=A_{\xi+\rho}/A_\rho.
\end{equation}

For any $\nu \in \X$, recall $\Om_\nu$ from \eqref{eq:extended-orbit-identification}.
\begin{lem}\label{lem:character-linkage}
For any $\nu \in \X$, we have $r(\chi_\nu)\in\mathsf{R}_{\Om_\nu}$.
\end{lem}
\begin{proof}
We first assume that $\nu$ is dominant, i.e., $\nu \in \X_+$. By \eqref{eq:extended-dot-equivalence} and the linkage principle \eqref{eq:big-character-linkage}, all composition factors of $\De_{q}(\nu)$ are contained in the set $\{L_q(\eta): \eta \in \X_+, \Om_{\eta} = \Om_{\nu}\}$. Moreover, for $\eta = \eta_0 + \ell\eta_1$ with $\eta_0 \in \X_\ell$ and $\eta_1 \in \X_+$, we have $\overline{\eta+\rho} = \overline{\eta_0+\rho}$, so $\Om_{\eta} = \Om_{\eta_0}$. Therefore, by \eqref{eq:restriction-frobenius-3}, we have 
\begin{equation}\begin{aligned}
 r(\chi_\nu)  = [\De_q(\nu)|_{\ul}] \in \sfR_{\Om_{\nu}},
\end{aligned}
\end{equation}
where we have identified
\begin{equation}
 \sfR_{\Om_{\nu}}= \operatorname{span}_{\C}\{[L_q(\eta)|_{\ul}]: \eta \in \X_+, \Om_{\eta} = \Om_{\nu}\} = \operatorname{span}_{\C}\{[L(\eta_0)]: \eta_0 \in \X_\ell, \Om_{\eta_{0}} = \Om_{\nu}\} .
\end{equation}

For non-dominant $\nu$, there are two cases. If there exists $w \in W$ such that $\nu = w \cdot \lambda$ for some dominant $\lambda \in \X_+$, then $A_{\nu+\rho} = A_{w(\lambda+\rho)} = \sgn(w)A_{\lambda+\rho}$, so $\chi_{\nu} = \sgn(w)\chi_{\lambda}$. Since $\Om_{\nu} = W\overline{w(\lambda+\rho)} = \Om_{\lambda}$, the statement of the lemma follows from the dominant case. Otherwise, $W\cdot \nu \cap \X_+ = \emptyset$, which means that $\nu+\rho$ is fixed by a reflection $s \in W$. In this case, $A_{\nu+\rho} = A_{s(\nu+\rho)} = -A_{\nu+\rho}$, so $\chi_{\nu} = 0$ (see also \cite[Cor.\ II.5.5(a) and Prop.\ II.5.10]{Jan87}), and we are done.
\end{proof}

\begin{eg}[Restriction and linkage for $\s_2$]\label{eg:sl2-frobenius}
Take $\nu=7=2+5$. By \eqref{eq:restriction-frobenius-1}, the simple quotient $L_q(7)$ of $\Delta_q(7)$ has character $\chi_2(z)(z^5+z^{-5})$ and restricts to $L(2)^{\oplus 2}$. The Weyl character has two additional weights, $1$ and $-1$. Hence
\[
 \chi_7(z)=\chi_2(z)(z^5+z^{-5})+\chi_1(z),\qquad
 r(\chi_7)=2[L(2)]+[L(1)].
\]
Since $7+1\equiv-2\pmod5$, Lemma~\ref{lem:character-linkage} places both constituents in the block $\Om_7 = O_2$, in agreement with Example~\ref{eg:sl2-blocks}.
\end{eg}

\section{A normalized basis of projective characters}\label{sec:projectives}
This section constitutes the technical heart of the paper. 
We develop here the two key ingredients: a special basis for $\sfP$ and a linear functional on $\sfR$ extracting the multiplicity of the Steinberg module. 
We will see in Section \ref{sec:main} that they play important roles in the proof of our main results, especially in the computation of the matrix coefficients of the Fourier transform $\LMS$.

\subsection{A basis for \texorpdfstring{$\sfP$}{}}\label{subsec:orb-basis}

Let $\pi_0: \C[\X] \surj \C[\A]$ be the natural projection, given by $\pi_0(e^{\ld}) = e_{\bar\ld}$ for $\ld \in \X$. Since $\pi_0$ is $W$-equivariant, its restriction to $W$-invariants is a surjective ring homomorphism (recall the identification \eqref{eq:S-CXW})
\begin{equation}\label{eq:pimap}
 \pi := \pi_0|_{\C[\X]^W}:\mathsf{S} \cong \C[\X]^W \longrightarrow\C[\A]^W,\qquad \pi(\sum_{\ld \in \X} c_{\ld} e^\ld) = \sum_{a \in \A} (\sum_{\ld \in \X, \ol{\ld} = a} c_{\ld}) e_{a},
\end{equation}
where $\{e_a: a \in \A\}$ is the basis we fix for $\C[\A]$ (see Section \ref{subsec:weil}). In particular, for any $\widetilde{V} \in \Ul\dmod$, we have
\begin{equation}
\pi([\widetilde{V}]_{\sfS}) = \sum_{a \in \A} (\sum_{\ld \in \X, \bar\ld = a} \dim(\widetilde{V}_{\ld})) e_a.
\end{equation}
On the other hand, for any $V \in \ul\dmod$, let $V = \bigoplus_{a \in \A} V_a$ be its weight decomposition, where $V_a = \1_a V$ (recall \eqref{eq:torus-idempotent}). 
Define $\ol{\ch}: \sfR \to \C[\A]$ by $\ol{\ch}([V]) := \sum_{a \in \A} \dim(V_a) e_a$ for any $V \in \ul\dmod$, then by \eqref{eq:u-mod-wt-decomp}, we have 
\begin{equation}
    \pi = \ol{\ch} \circ r.
\end{equation} 
Therefore, by the surjectivity of $r$, we have $\Img(\ol{\ch}) = \Img(\ol{\ch} \circ r) = \Img(\pi) = \C[\A]^W$, and we will write 
\begin{equation}\label{eq:ol-ch}
\ol{\ch}: \sfR \to \C[\A]^W, \quad \ol{\ch}([V]) = \sum_{a \in \A} \dim(V_a) e_a
\end{equation}
from now on.
The above discussion can be summarized in the following commutative diagram of surjective $\C$-algebra homomorphisms:
\begin{equation}
\begin{gathered}
\xymatrix@C+3em{
\sfS \ar[r]^-{\cong} \ar@{->>}[dr]^-{\pi} \ar@{->>}[d]_-{r}& \C[\X]^W \ar@{->>}[d]\\
\sfR \ar@{->>}[r]^-{\ol{\ch}}& \C[\A]^W}
\end{gathered}\ .
\end{equation}

\begin{rem}\label{rmk:ker-ch-rad-R}
Recall that the character $\ch_{V}(h) := \Tr_V(h)$ for $V \in \ul\dmod$ and $h \in \ul$ can be extended to a linear map $\ch: \sfR \to \ul^*$. Then for any $x \in \sfR$, we have $\ol{\ch}(x) = \sum_{a \in \A} \ch_x(\1_a) e_a$. Therefore, by the proof of \cite[Lem.\ 3.8]{Lac}, we have $\ker(\ol{\ch}) = \rad(\sfR)$, the radical of $\sfR$.
\end{rem}

Recall \eqref{eq:st-def} and \eqref{eq:proj-mod}. From now on, we denote
\begin{equation}
\sigma_0 := [\St] \in \sfR, \quad
d_0 := \dim(\St) = \ell^{|\Phi_+|}, \quad\text{and}\quad
\sfP := \sfP(\ul).
\end{equation}

\begin{lem} \label{lem:P-property}
The following statements hold for $\sfP$.
\begin{enumerate}
\item[(1)] $\sfP = \sigma_0\sfR$.
\item[(2)] $\mathrm{dim}\ \mathsf{P}=|\AW|$.
\item[(3)] $\mathsf{P}=\mathrm{Soc}(\mathsf{R})$, the maximal semisimple submodule of $\mathsf{R}$. In particular  $\sigma_0 \rad\mathsf{R}=0$.
\end{enumerate}
\end{lem}
\begin{proof}
See \cite[Prop.\ 3.6, Thm.\ 3.7, and Cor.\ 4.1]{Lac}. The last annihilation statement can also be found in \cite[Lem.\ 5.3]{LacCenter}.
\end{proof}

As an ideal in $\sfR$, $\sfP$ is naturally an $\sfR$-module. Moreover, $\sfR$ acts on $\C[\A]^W$ via $\ol{\ch}$. 
\begin{lem}\label{lem:psi}
For any $f \in \C[\A]^W$, pick $\widetilde f \in \mathsf{S}$ such that $\pi(\widetilde f)=f$. Then the map 
\begin{equation}\label{eq:mapM}
 \psi:\C[\A]^W\longrightarrow\mathsf{P},\qquad
 \psi(f):=\sigma_0 r(\widetilde f)
\end{equation}
is a well-defined isomorphism of $\mathsf{R}$-modules.
\end{lem}

\begin{proof}
To check well-definedness, take two lifts $\widetilde f_1,\widetilde f_2 \in\sfS$ of $f$. By Remark \ref{rmk:ker-ch-rad-R}, $\overline{\ch}\bigl(r(\widetilde f_1)-r(\widetilde f_2)\bigr)=0$ implies $r(\widetilde f_1)-r(\widetilde f_2)\in\rad\mathsf{R}$, so $\sigma_0 (r(\widetilde f_1)-r(\widetilde f_2))=0$ by Lemma \ref{lem:P-property} (3). 

Clearly, $\psi$ is linear. Its surjectivity follows from $\mathsf{P}=\sigma_0\mathsf{R}$ and the surjectivity of $r$. Since both $\C[\A]^W$ and $\mathsf{P}$ have dimension $|\AW|$, $\psi$ is an isomorphism of vector spaces.

Finally, we compare $\C[\A]^W$ and $\sfP$ as $\sfR$-modules. 
For any $x \in \sfR$, and $f \in \C[\A]^W$, pick $\widetilde{x}, \widetilde{f}\in \mathsf{S}$ such that $r(\widetilde{x})=x$ and $\pi(\widetilde{f}) = f$. Then $\pi(\widetilde{x}\widetilde f) = \pi(\widetilde{x})\pi(\widetilde{f}) = \overline{\ch}(x)f$, so $\psi(\overline{\ch}(x)f) = \sigma_0 r(\widetilde{x}\widetilde{f})$ by definition. 
Therefore,
\begin{equation}\label{eq:Psi-module}
 x\cdot \psi(f)=r(\widetilde{x})\sigma_0 r(\widetilde f)
 =\sigma_0 r(\widetilde{x}\widetilde f)
 =\psi\bigl(\overline{\ch}(x)f\bigr),
\end{equation}
which implies that $\psi$ is an $\sfR$-module isomorphism.
\end{proof}
In particular, note that $e_0 \in \C[\A]^W$. Since $e^0 \in \C[\X]^W$ and $\pi(e^0) = e_0$, and $r(e^0)$, being the unit of $\sfR$, is the class of the trivial module of $\ul$, we have $\psi(e_0) = \sigma_0$.

\begin{eg}[Two lifts of $h_2$ for $\s_2$]\label{eg:sl2-ring}
Since $3\equiv-2\pmod5$, both $z^2+z^{-2}$ and $z^3+z^{-3}$ lift $h_2$. In terms of Weyl characters, these lifts are $\chi_2-\chi_0$ and $\chi_3-\chi_1$. Their restrictions differ by the nonzero class
\[
 \delta=[L(2)]-[L(0)]-[L(3)]+[L(1)].
\]
Both restrictions have reduced character $h_2$, so $\delta\in\rad\sfR$ and $\sigma_0\delta=0$. Thus the two lifts give the same $\psi(h_2)$.
\end{eg}

Now we have all the ingredients in place to define a special basis for $\sfP$.

Recall from \eqref{eq:hO} that for $\Om \in \AW$,  $h_\Om =\sum_{a\in \Om}e_a \in \C[\A]^W$. Define
\begin{equation}\label{eq:pO}
 p_\Om := \psi(h_\Om)\in \sfP.
\end{equation}
Note that $p_{\{0\}}=\psi(h_{\{0\}}) = \psi(e_{0}) = \sigma_0 = [\St]$. In the following, we simply write $p_0$, $h_0$ for $p_{\{0\}}$, $h_{\{0\}}$ respectively.
By Lemmas \ref{lem:P-property} and \ref{lem:psi}, $\{p_\Om \mid \Om \in \AW\}$ is a basis for $\sfP$. 

We will use the following two linear functionals on $\C[\A]^W$. 

\begin{defn}\label{def:aug-and-e0-map}
The augmentation on $\C[\A]^W$ is defined to be 
\begin{equation}
\brkt{-}: \C[\A]^W \to \C, \quad \brkt{\sum_{a \in \A} f_a e_a} := \sum_{a \in \A} f_a.
\end{equation}     
Define
\begin{equation}
e_0^*: \C[\A]^W \to \C, \quad  e_0^*(h_{\Om}) = \delta_{\Om, \{0\}}
\end{equation}
for any $\Om \in \AW$.
\end{defn}

The dimension of $\ul$-modules can be extended linearly to a ring homomorphism $\dim: \sfR \to \C$, and $\dim(p_{\Om})$ can be computed as follows. 
By \eqref{eq:ol-ch}, we have $\dim(x) = \brkt{\ol{\ch}(x)}$ for any $x \in \sfR$. 
In particular, since both $\dim$ and $\ol{\ch}$ are ring homomorphisms, and $\ol{\ch}$ is surjective, $\brkt{-}$ is also a ring homomorphism.
Now, for any $f \in \C[\A]^W$, pick $\widetilde{f} \in \sfS$ such that $\pi(\widetilde{f}) = f$. By definition, we have 
\begin{equation}
\dim \psi(f) = \brkt{\ol{\ch}(\psi(f))} = \brkt{\ol{\ch}(\sigma_0 r(\widetilde{f}))} = \brkt{\ol{\ch}(\sigma_0)} \brkt{\ol{\ch} (r(\widetilde{f}))} = \dim(\St) \brkt{\pi(\widetilde{f})} = d_0 \brkt{f},
\end{equation}
where we have fixed $d_0 = \dim(\St)$. 
Since for any $\Om \in \AW$, $\brkt{h_\Om} = |\Om|$, we immediately obtain
\begin{equation}\label{eq:dim}
 \dim (p_\Om)=d_0|\Om|.
\end{equation}

By definition, $e_0^*$ extracts the coefficient of $e_0 = h_0$ in elements of $\C[\A]^W$. In the next lemma, we show that $e_0^*$ can in fact be used to extract the multiplicity of $\sigma_0 = [\St]$ in elements of $\sfP$. 
Recall \eqref{eq:supp} again for the subspace $\sfR_{\Om}$ of $\sfR$ supported in $\Om$.

\begin{lem}\label{lem:block}
For any $\Om\in\AW$, we have $p_{\Om} \in \sfR_{\Om}$. Consequently, for any $f\in\C[\A]^W$,
\begin{equation}\label{eq:coeff}
 \operatorname{mult}_{\St}(\psi(f))=e_{0}^*(f).
\end{equation}
Moreover, for every $\widetilde{x} \in\mathsf S$, we have $\operatorname{mult}_{\St}(r(\widetilde{x})p_\Om)=e_{0}^*(\pi(\widetilde{x})h_\Om)$.
\end{lem}
\begin{proof}
Choose $\nu \in \X$ such that $\bar\nu \in \Om$. 
Recall from \eqref{eq:extended-orbit-identification} that this means $\Om = W\bar\nu = \Om_{\nu-\rho}$.
Now consider
\[ f_\nu=\frac1{|\stab(\bar\nu)|}\sum_{w\in W}e^{w\nu} \in \C[\X]^W \cong \sfS,\]
where $\stab(\bar\nu) \subseteq W$ is the stabilizer of $\bar{\nu}$.
We have 
\begin{equation}
\pi(f_{\nu}) = \frac{1}{|\stab(\bar\nu)|} \sum_{w \in W} e_{w\bar\nu} = \frac{1}{|\stab(\bar\nu)|}\sum_{a \in W\bar\nu} |\stab(\bar\nu)| e_{a} = \sum_{a \in \Om} e_a = h_{\Om}
\end{equation}
and $p_\Om=\sigma_0 r(f_\nu)$.

Recall from \eqref{eq:virtual-Weyl-character} that $\chi_\lambda=A_{\lambda+\rho}/A_\rho \in \sfS$ for $\lambda \in \X$, where $A_\eta=\sum_w\operatorname{sgn}(w)e^{w\eta}$. 
Since $r(\chi_{(\ell-1)\rho}) = \sigma_0$ (see \eqref{eq:St-as-r-value}), we have 
\begin{equation}
p_\Om = r(\chi_{(\ell-1)\rho}) r(f_\nu) = r(\chi_{(\ell-1)\rho}\cdot f_\nu).
\end{equation}
Moreover, by the $W$-invariance of $\sum_w e^{w\nu}$, we have $A_{\ell\rho}\sum_w e^{w\nu} =\sum_w A_{\ell\rho+w\nu}$.
Thus, we have
\begin{equation}\label{eq:weyl}
 \chi_{(\ell-1)\rho}\cdot f_\nu=\frac1{|\stab(\bar \nu)|}\sum_{w\in W}\chi_{\ell\rho+w\nu-\rho}.
\end{equation}
Again by \eqref{eq:extended-orbit-identification}, for any $w\in W$, $\Om_{\ell\rho+w\nu-\rho}=W\overline{\ell\rho+w\nu}=W\bar\nu=\Om$.
Therefore, Lemma \ref{lem:character-linkage} and \eqref{eq:weyl} imply that
\begin{equation}
p_{\Om}= r(\chi_{(\ell-1)\rho}\cdot f_\nu)=\frac{1}{|\stab(\bar\nu)|}\sum_{w\in W}r(\chi_{\ell\rho+w\nu-\rho})\in\mathsf R_{\Om}.
\end{equation}

Note that $(\ell-1)\rho$ is the only weight $\mu \in \X_\ell$ with $\overline{\mu+\rho} = 0$, so $\sfR_{\{0\}} = \C[\St]$, and $\operatorname{mult}_{\St}$ vanishes on $\sfR_{\Om}$ for all $\Om \ne \{0\}$. 
Since $p_0=[\St]$, we have $\operatorname{mult}_{\St}(p_\Om)=\delta_{\Om,\{0\}}=e_0^*(h_\Om)$ for any $\Om \in \AW$, which implies \eqref{eq:coeff} by linearity, as $\{h_{\Om}: \Om \in \AW\}$ is a basis of $\C[\A]^W$ and $\psi(h_\Om) = p_\Om$.

Finally, by \eqref{eq:Psi-module}, for any $\widetilde{x} \in \sfS$, we have
\(r(\widetilde{x})p_{\Om} = r(\widetilde{x}) \psi(h_{\Om}) = \psi(\ol{\ch}(r(\widetilde{x}))h_\Om) = \psi(\pi(\widetilde{x}) h_{\Om})\),
and the last equality of the statement of the lemma follows from \eqref{eq:coeff}.
\end{proof}

Recall that simple $\ul$-modules are parametrized by the set $\X_{\ell}$ of $\ell$-restricted dominant weights, see \eqref{eq:X-ell}.

\begin{cor}\label{cor:pO-projective-normalization}
Let $\mu\in\X_\ell$, and let $P(\mu)$ be the projective cover of $L(\mu)$. Then
\begin{equation}\label{eq:pO-projective-normalization}
p_{\Om_\mu}=\frac{d_0|\Om_\mu|}{\dim P(\mu)}[P(\mu)].
\end{equation}
\end{cor}
\begin{proof}
All composition factors of $P(\mu)$ lie in the block of $L(\mu)$, so $[P(\mu)] \in \sfP \cap\sfR_{\Om_{\mu}}$ by Lemma \ref{lem:small-block-linkage}. On the other hand, $\{p_\Om: \Om \in \AW\}$ is a basis for $\sfP$ with $p_{\Om} \in \sfR_{\Om}$ by Lemma \ref{lem:block}, and $\sfR = \bigoplus_{\Om}\sfR_{\Om}$, so $\sfP \cap\sfR_{\Om_{\mu}} = \C p_{\Om_{\mu}}$. Hence $[P(\mu)] = c\cdot p_{\Om_\mu}$ for some $c \in \C$, and comparing dimensions using \eqref{eq:dim} gives $c = \dim P(\mu)/(d_0|\Om_\mu|)$.
\end{proof}

\begin{eg}[The projective basis for $\s_2$]\label{eg:sl2-projectives}
Write $p_a=p_{O_a}$. For $a=1,2$, formula \eqref{eq:weyl} becomes
$\chi_4(z)(z^a+z^{-a})=\chi_{4+a}(z)+\chi_{4-a}(z)$.
For instance, $\chi_5(z)=z^5+z^{-5}+\chi_3(z)$ gives $r(\chi_5)=2[L(0)]+[L(3)]$. Restricting both products as in Example~\ref{eg:sl2-frobenius} gives
\[
 p_0=[\St],\qquad p_1=2[L(0)]+2[L(3)],\qquad p_2=2[L(1)]+2[L(2)].
\]
These classes have dimensions $5,10,10$, respectively. Since $\ol{\ch}([L(1)])=h_1$, the product in Example~\ref{eg:sl2-orbits} gives
\[
 [L(1)]p_1=\psi(h_1^2)=2p_0+p_2.
\]
Thus the Steinberg multiplicity is $e_0^*(h_1^2)=2$, while the dimension is $d_0\brkt{h_1^2}=5\cdot4=20$.
\end{eg}

\subsection{The Steinberg multiplicity}\label{subsec:St-mult}
From now on, we apply the constructions of Section \ref{subsec:higman-definition} to $\Hl = \ul$, with the integral $\Ld \in \ul$ and the cointegral $\ld \in \ul^*$ normalized as in Convention \ref{conv:normalization}.
In order to explicitly compute $\LMS$, we transport it to $\ul^*$ via $\phi$. More precisely, consider 
\begin{equation}
\LMS':= \phi \LMS \phi^{-1} = \phi J:\ul^*\longrightarrow\ul^*.
\end{equation}
By definition, we have the following commutative diagram:
\begin{equation}
\begin{gathered}
\xymatrix@C=5em@R=3em{
\ul^* \ar[r]^-{\LMS'}  \ar[dr]^-{J}
& \ul^*  \\
\ul \ar[u]^-{\phi}\ar[r]_-{\LMS}
& \ul \ar[u]_-{\phi}
}
\end{gathered} \ .
\end{equation}
Recall from \eqref{eq:zhig-via-qch} that $\phi(\zhig) = \qch(\sfP)$ for the Higman ideal $\zhig = \zhig(\ul)$, and that $\LMS$ preserves $\zhig$. Hence the above diagram restricts to
\begin{equation}
\begin{gathered}
\xymatrix@C=5em@R=3em{
\qch(\sfP) \ar[r]^-{\LMS'} \ar[dr]^-{J}
& \qch(\sfP) \\
\zhig \ar[u]^-{\phi} \ar[r]_-{\LMS}
& \zhig \ar[u]_-{\phi}}
\end{gathered} \ .
\end{equation}
Then we would like to compute the matrix coefficients of $\LMS'$ with respect to the basis $\{\qch_{p_{\Om}}: \Om \in \AW\}$ of $\qch(\sfP)$. To achieve this goal, we first evaluate $\LMS'\qch_{p_{\Om}}$ on a special element of $\ul$, namely, the pivot element $g = K_{2\rho}$.

\begin{defn}\label{def:D-map}
Define $D: \mathsf{R}\to \C$ to be the following linear functional on $\sfR$:
\begin{equation}\label{eq:D}
D: \mathsf{R}\to \C\,,\quad 
D(x) :=(\LMS'\qch_{x})(g)
=\lambda\bigl(S(J(\qch_{x})) \cdot g\bigr)
\end{equation}
for all $x \in \sfR$, where the second equality follows from $\LMS' = \phi J$ and the definition \eqref{eq:radford} of $\phi$. 
\end{defn}

Recall the multi-index conventions \eqref{eq:multi-index-K} and \eqref{eq:multi-index-EF}.

% The following lemma identifies this Fourier pullback of dimension with a nonzero scalar multiple of the Steinberg-multiplicity functional. 

\begin{lem}\label{lem:V-functional}
Denote $\kappa := D([\St])$. Then $\kappa \ne 0$ and 
\begin{equation}\label{eq:steinberg}
D(x)=\kappa \cdot \operatorname{mult}_{\St}(x)
\end{equation}
for all $x \in \sfR$.
\end{lem}
\begin{proof}
We first show that $D$ is supported on $\mathsf{R}_{\{0\}}$, i.e., it vanishes on every simple class other than $\sigma_0 = [\St]$. 
Set $\mathbf t=(\ell-1, \dots, \ell-1)\in\{0,\ldots,\ell-1\}^{I}$.
% , and write $E_{\mathrm{top}}=E_{\mathbf t}$ and $F_{\mathrm{top}}=F_{\mathbf t}$.
By the formula for the right cointegral in \cite[Sec.\ 2.1]{DRGP20}, we have
\begin{equation}\label{eq:lambda-zero}
\lambda(F_{\mathbf m}K_a E_{\mathbf n})=0 \qquad \text{for any $a \in \A$ if }(\mathbf m,\mathbf n)\ne(\mathbf t,\mathbf t).
\end{equation}
Let $\ul^{+}$, $\ul^{-}$ and $\ul^{0}$ be the subalgebras of $\ul$ spanned by the $E_{\bfm}$'s, the $F_{\bfm}$'s and the $K_a$'s respectively. With respect to the $\Y$-grading of $\ul$, an element $E_{\bfm}$ has degree $|\bfm| = \sum_i m_i\beta_i$, whose height $\brkt{|\bfm|, \rho^\vee} = \sum_i m_i\brkt{\beta_i, \rho^\vee}$ is strictly smaller than that of $|\mathbf{t}|$ unless $\bfm = \mathbf{t}$, where $\rho^\vee=\frac12\sum_{\alpha\in\Phi_+}\alpha^\vee$. In particular, $|\bfm| = |\mathbf{t}|$ if and only if $\bfm = \mathbf{t}$. Denote by $(\ul^{\pm})_d$ the homogeneous component of $\ul^{\pm}$ of degree $d \in \Y$. Then every element of $(\ul^{+})_d$ with $d \ne |\mathbf{t}|$ (resp.\ of $(\ul^{-})_{d}$ with $d \ne -|\mathbf{t}|$) is a linear combination of the $E_{\bfn}$'s (resp.\ $F_{\bfm}$'s) with $\bfn \ne \mathbf{t}$ (resp.\ $\bfm \ne \mathbf{t}$), and \eqref{eq:lambda-zero} together with \eqref{eq:K-commutes} shows that
\begin{equation}\label{eq:lambda-zero-2}
\lambda(K_a\, y\, x\, K_b)=0 \qquad \text{for any $a, b \in \A$}
\end{equation}
whenever $y \in \ul^{-}$ and $x \in \ul^{+}$ are homogeneous with $(\deg y, \deg x) \ne (-|\mathbf{t}|, |\mathbf{t}|)$.

By \eqref{eq:monodromy-form} and the definition of $D$, for any $x \in \sfR$, we have
\begin{equation}\label{eq:D-expansion}
D(x) = \sum_{\star} \gamma_{\star} \cdot \qch_x(K_{a}F_{\bfm}E_{\bfn}) \cdot \ld\big(S(K_{b})S(F_{\bfn})S(E_{\bfm})g\big).
\end{equation}
The antipode $S$ preserves the $\Y$-grading of $\ul$ as well as the Hopf subalgebras $\ul^{0}\ul^{-}$ and $\ul^{+}\ul^{0}$ (see \eqref{eq:hopf}). Therefore, $S(F_{\bfn}) \in \ul^{0}\cdot(\ul^{-})_{-|\bfn|}$ and $S(E_{\bfm}) \in (\ul^{+})_{|\bfm|}\cdot \ul^{0}$, where we move all toral elements to the left of $\ul^{-}$ and to the right of $\ul^{+}$ by \eqref{eq:K-commutes}. By \eqref{eq:lambda-zero-2}, only the terms with $|\bfn| = |\bfm| = |\mathbf{t}|$, i.e., with $\mathbf m=\mathbf n=\mathbf t$, contribute to \eqref{eq:D-expansion}. Moving $K_a$ past $F_{\bft}$ by \eqref{eq:K-commutes}, we conclude that there exist scalars $c_a\in\C$ for $a \in \A$, independent of $x$, such that
\[
D(x)=\sum_{a\in\A}c_a\qch_x(F_{\bft}K_a E_{\bft})
\]
for all $x\in\sfR$. In particular, if $E_{\bft}V=0$ for some $V \in \umod$, then $D([V])=0$.

As is mentioned in Section \ref{sec:quantum}, every simple $\ul$-module is the restriction of $L_q(\nu)\in\bigUmod$ for some $\nu\in \X_\ell$ (meaning it satisfies $0\leq\langle\nu,\alpha_i^\vee\rangle\leq\ell-1$ for all $i$). 
Recall that $\rho^\vee=\frac12\sum_{\alpha\in\Phi_+}\alpha^\vee$. For any $\nu \in \X_\ell$, if $\nu\ne(\ell-1)\rho$, we have 
\begin{equation}\label{eq:ht-bound}
 \langle\nu,\rho^\vee\rangle
 <(\ell-1)\langle\rho,\rho^\vee\rangle.    
\end{equation}
Indeed, $(\ell-1)\rho-\nu$ is nonzero dominant, and $\rho^\vee$ is strictly positive on nonzero dominant weights. 

Now let $\nu \in \X_{\ell}$, and consider the weight decomposition $L_q(\nu) = \bigoplus_{\mu \in \X} L_q(\nu)_{\mu}$. By the highest-weight property, for every weight $\mu$ of $L_q(\nu)$, $\langle\mu,\rho^\vee\rangle\leq\langle\nu,\rho^\vee\rangle$. Since the weights of $L_q(\nu)$ are $W$-invariant, we can apply this inequality to the weight $w_0\mu$, where $w_0\in W$ is the longest element. Using $w_0^{-1}\rho^\vee=-\rho^\vee$, we obtain $-\langle\mu,\rho^\vee\rangle = \langle\mu,w_{0}^{-1}\rho^\vee\rangle = \langle w_0\mu,\rho^\vee\rangle \le \langle\nu,\rho^\vee\rangle$. Hence, every weight $\mu$ of $L_q(\nu)$ satisfies
\begin{equation}\label{eq:mu-ht}
    -\langle\nu,\rho^\vee\rangle\leq\langle\mu,\rho^\vee\rangle\leq\langle\nu,\rho^\vee\rangle.
\end{equation}
Moreover, for every weight $\mu$ of $L_q(\nu)$, we have $E_{\bft}L_q(\nu)_{\mu} \subseteq L_q(\nu)_{\mu+2(\ell-1)\rho}$, since $|\mathbf{t}| = (\ell-1)\sum_{\alpha \in \Phi_{+}}\alpha = 2(\ell-1)\rho$. If $\nu \ne (\ell-1)\rho$, then by \eqref{eq:ht-bound} and \eqref{eq:mu-ht},
\begin{equation}
\begin{split}
& \langle \mu+2(\ell-1)\rho, \rho^\vee\rangle = \langle\mu,\rho^\vee\rangle + 2(\ell-1) \langle\rho,\rho^\vee\rangle\\ 
\ge & -\langle\nu,\rho^\vee\rangle + 2(\ell-1) \langle\rho, \rho^\vee\rangle > (\ell-1)\langle\rho, \rho^\vee\rangle > \langle\nu,\rho^\vee\rangle.
\end{split}
\end{equation}
By \eqref{eq:mu-ht}, the above inequality implies that $\mu+2(\ell-1)\rho$ is not a weight of $L_q(\nu)$. Therefore, $E_{\bft}$ acts by zero on every simple module of $\ul$ other than $\St$, which has highest weight $(\ell-1)\rho$, and so $D([L(\nu)]) = 0$ for all $\nu \in \X_\ell$ with $\nu \ne (\ell-1)\rho$. Since $D$ is linear and the classes of simple modules form a basis of $\sfR$, we obtain $D(x) = D([\St])\cdot\operatorname{mult}_{\St}(x)$ for all $x \in \sfR$, which is \eqref{eq:steinberg} with $\kappa=D([\St])$.

Next, we show that $D$ is not identically zero.
Since $\LMS'$ restricts to an invertible operator on $\qch(\mathsf P)$, and $[\St]\in\mathsf P$, there exists $p\in\mathsf P$ such that
$\LMS'\qch_p=\qch_{\St}$. Hence
\[
D(p)=(\LMS'\qch_p)(g)=\qch_{\St}(g)=\Tr_{\St}(g^{-1}g)=\dim\St\ne0.
\]
Consequently, $\kappa\ne0$. 
\end{proof}

\begin{eg}[The top PBW term for $\s_2$]\label{eg:sl2-toptrace}
Here $E_{\bft}=E^4$ kills $L(0),\ldots,L(3)$. On $\St$, only the lowest weight vector contributes to the trace. Applying $E^4$ raises it to weight $4$, and $F^4$ returns it to weight $-4$. Thus
\[
 \qch_{\St}(F^4K^jE^4)=q^{4(j+1)}\bigl([4]_q!\bigr)^2\ne0,
 \qquad [4]_q!=\prod_{i=1}^4\frac{q^i-q^{-i}}{q-q^{-1}}.
\]
Applying \eqref{eq:steinberg} to the product in Example~\ref{eg:sl2-projectives} gives $D([L(1)]p_1)=2D(p_0)+D(p_2)=2\kappa$.
\end{eg}

\section{Isomorphism of \texorpdfstring{$\SL_2(\Z)$}{SL(2,Z)}-representations and congruence kernel}\label{sec:main}
\subsection{Statements of the main results}\label{subsec:identification}
For any $\Om \in \AW$, define
\begin{equation}\label{eq:zO}
 z_\Om := \phi^{-1}(\qch_{p_\Om}) \in \zhig(\ul).
\end{equation}
Since $\qch$ is injective and $\{p_\Om \mid \Om \in \AW\}$
is a basis for $\sfP$, it follows from \eqref{eq:zhig-via-qch}
that $\{z_\Om \mid \Om \in \AW\}$ is a basis for $\zhig(\ul)$. In particular, $\dim \zhig(\ul) = |\AW|$.

Define the linear isomorphism
\begin{equation}\label{eq:comparison-map}
 \cU: \zhig(\ul) \longrightarrow \C[\A]^W,\qquad
 \cU(z_\Om) := h_\Om
\end{equation}
for all $\Om \in \AW$.

Recall the finite quadratic module $(\A,Q)$ from Example~\ref{eg:rootdata}, where $\A=\X/\ell\X$,
$Q(a)=q^{-(a,a)}$ and $B(a,b) = q^{2(a,b)}$, with Gauss sum $\Gamma(Q) = \frac{1}{\sqrt{N}}\sum_{a \in \A} Q(a)$, and recall the operators $\bigWeilS$, $\bigWeilT$ on $\C[\A]$ from \eqref{eq:weil} and the $W$-invariant Weil representation $\ourWeil$ from \eqref{eq:ourWeil}, so that 
\[ 
\ourWeil(\fs) = \Gamma(Q)^{-1}\bigWeilS|_{\C[\A]^W}, \qquad \ourWeil(\ft) = \bigWeilT|_{\C[\A]^W}.
\]
Recall also that $N=|\A|$, $d_0=\dim(\St)$ and $\kappa=D([\St])\in\C^\times$ as in Lemma~\ref{lem:V-functional}.

We call the composition $\SL_2(\Z) \xrightarrow{\ourWeil} \GL(\C[\A]^W) \to \PGL(\C[\A]^W)$ the projectivization of $\ourWeil$, and denote it by $\ol{\ourWeil}$. The projectivization of $\rhoAQ$ is similarly defined.

\begin{thm}\label{thm:main-proj}
Let $\g$ be a simply-laced complex simple Lie algebra and let $\ell$ satisfy \eqref{eq:assumptions}.
Then, the restrictions of $\LMS$ and $\LMT$ to $\zhig(\ul)$ satisfy
\begin{align}
 \cU \LMS\cU^{-1}
 &= \frac{\kappa}{d_0\sqrt N}
    \bigWeilS^{-1}|_{\C[\A]^W}, \label{eq:S}\\
 \cU \LMT \cU^{-1}
 &= q^{(\rho,\rho)}
    \bigWeilT|_{\C[\A]^W}. \label{eq:T}
\end{align}
Moreover, we have $\kappa^2 = d_0^2 N$. 
Consequently, $\cU$ is an isomorphism of projective representations of $\SL_2(\Z)$
\begin{equation}
\cU: (\zhig(\ul), \HigProj) \xrightarrow[\mathrm{proj}]{\ \cong\ }  (\C[\A]^W, \ol{\ourWeil})
\end{equation}
between $\HigProj$ on $\zhig(\ul)$ and the projectivization $\ol{\ourWeil}$ of the $W$-invariant Weil representation on $\C[\A]^W$.
\end{thm}

Together with Corollary \ref{cor:higman-congruence} below, Theorem \ref{thm:main-proj} proves Conjecture \ref{conj:higman-congruence} for $\ul$: the kernel of $\HigProj$ is a congruence subgroup of level $\ell$, and $\ell$ is the projective order of $\LMT|_{\zhig(\ul)}$. The proof of Theorem \ref{thm:main-proj} will be given in Section \ref{subsec:proof}.

With a proper choice of lifting scalars, we also have an isomorphism of linear $\SL_2(\Z)$-representations.

\begin{thm}\label{thm:main-linear}
Under the assumptions of Theorem~\ref{thm:main-proj}, let
\begin{equation}\label{eq:linear-factors}
 \varpi := \frac{d_0\sqrt N\,\Gamma(Q)}{\kappa},
 \qquad
 \vartheta := q^{-(\rho,\rho)}.
\end{equation}
Then, the pair $(\varpi, \vartheta)$ satisfies the lifting condition \eqref{eq:lifting-condition}, and $\cU$ is an isomorphism of linear $\SL_2(\Z)$-representations
\begin{equation}
 \cU: (\zhig(\ul),\HigRep_{\varpi,\vartheta})
 \xrightarrow{\ \cong\ }
 (\C[\A]^W,\ourWeil).
\end{equation}
\end{thm}
\begin{proof}
By definition and Theorem \ref{thm:main-proj}, we have 
\begin{equation}
\cU (\varpi\LMS) \cU^{-1} = \frac{d_0\sqrt N\,\Gamma(Q)}{\kappa} \cdot \frac{\kappa}{d_0\sqrt N} \bigWeilS^{-1}|_{\C[\A]^W} = \Gamma(Q)\bigWeilS^{-1}|_{\C[\A]^W} = \ourWeil(\fs^{-1})
\end{equation}
and 
\begin{equation}
    \cU(\vartheta\LMT)\cU^{-1} = q^{-(\rho,\rho)}\cdot q^{(\rho, \rho)} \bigWeilT|_{\C[\A]^W} = \ourWeilT.
\end{equation}
It remains to verify \eqref{eq:lifting-condition}. First, $\varpi^4 = \Gamma(Q)^4 = 1$ because $\kappa^2 = d_0^2N$ by Theorem \ref{thm:main-proj} and $N$ is odd. Next, since $\ourWeil$ is a representation of $\SL_2(\Z)$, the two displayed equalities above imply that the restrictions of $\LMS$ and $\LMT$ to $\zhig = \zhig(\ul)$ satisfy $(\varpi\LMS\cdot\vartheta^{-1}\LMT^{-1})^3 = (\varpi\LMS)^2$. Comparing this with the restriction of \eqref{eq:ST3-1} to $\zhig \ne 0$, we obtain $\varpi\,\vartheta^{-3}\ld(v)^{-1} = 1$, i.e., $\vartheta^{-3} = \ld(v)\varpi^{-1}$. Hence $\HigRep_{\varpi,\vartheta}$ is defined, and the two displayed equalities show that $\cU$ intertwines $\HigRep_{\varpi,\vartheta}$ with $\ourWeil$ on the generators $\fs^{-1}$ and $\ft$ of $\SL_2(\Z)$.
\end{proof}

\begin{rem}\label{rem:sign-and-lambda-v}
\begin{enumerate}
\item[(1)] The proof of Theorem \ref{thm:main-linear} determines the value of the cointegral on the ribbon element: $\ld(v) = \varpi\,\vartheta^{-3} = q^{3(\rho,\rho)}\varpi$.
\item[(2)] Recall from Convention \ref{conv:normalization} that the normalized pair $(\Ld,\ld)$ is unique up to a simultaneous sign. Replacing $(\Ld,\ld)$ by $(-\Ld,-\ld)$ replaces $\phi$, $\LMS$, $\kappa$ and each $z_{\Om}$ by their negatives, hence also $\cU$ and $\cU\LMS\cU^{-1}$, while $\cU\LMT\cU^{-1}$ is unchanged. Since $\kappa^2 = d_0^2N$, we may therefore fix the sign of $(\Ld,\ld)$ so that $\kappa = d_0\sqrt{N}$. With this choice, Theorems \ref{thm:main-proj} and \ref{thm:main-linear} read $\cU\LMS\cU^{-1} = \bigWeilS^{-1}|_{\C[\A]^W}$ and $\varpi = \Gamma(Q)$.
\item[(3)] By Remark \ref{rem:liftings}, any other linear lifting of $\HigProj$ is of the form $\chi\ot\HigRep_{\varpi,\vartheta}$ for a character $\chi$ of $\SL_2(\Z)$.
\end{enumerate}
\end{rem}

A subgroup $G \subseteq \SL_2(\Z)$ is called a congruence subgroup if it contains the principal congruence subgroup $\Gamma(m) = \ker(\SL_2(\Z) \to \SL_2(\Z/m\Z))$ for some positive integer $m$, and it is of level $n$ if $n$ is the smallest such integer. 

It is well known that the kernels of both the Weil representation $\rhoAQ$ associated to $(\A,Q)$ and its projectivization are congruence subgroups of level $\ell$. 
A quick argument can be given as follows. 
The projectivization of $\rhoAQ$ can be viewed as the projective $\SL_2(\Z)$ representation associated to the modular fusion category associated to $(\A, Q)$ (see \cite[Sec.\ 8]{EGNO}). 
By \cite[Thm.\ 6.8]{NS10}, its kernel is a congruence subgroup of level $\ell = \operatorname{lcm}\{\operatorname{ord}(q^{-(a,a)}): a \in \A\}$. 
Moreover, since $\rhoAQ$ is a linear lifting of the projective $\SL_2(\Z)$ representation of a modular fusion category, by \cite[Thm.\ II]{DLN15}, $\ker(\rhoAQ)$ is a congruence subgroup of level $\operatorname{ord}(\bigWeilT) = \ell$. 
Since $\ourWeil$ is a subrepresentation of $\rhoAQ$, we have $\ker(\rhoAQ) \subseteq \ker(\ourWeil) \subseteq \ker(\ol{\ourWeil})$.
Consequently, both $\ol{\ourWeil}$ and $\ourWeil$ have congruence subgroups of level dividing $\ell$ as their kernels.
In summary, combining the above discussion with Theorems \ref{thm:main-proj} and \ref{thm:main-linear}, we have
\begin{equation}\label{eq:kernel}
\Gamma(\ell) \subseteq \ker(\ourWeil) = \ker(\HigRep_{\varpi, \vartheta}) \subseteq  \ker(\ol{\ourWeil}) = \ker(\HigProj).   
\end{equation}

We can now establish the congruence property of $\HigProj$ and $\HigRep_{\varpi,\vartheta}$.
\begin{cor}\label{cor:higman-congruence}
Under the assumptions of Theorem \ref{thm:main-proj}, the kernels of the projective representation $\HigProj$ and its linear lifting $\HigRep_{\varpi,\vartheta}$ with $(\varpi,\vartheta)$ as in \eqref{eq:linear-factors} are congruence subgroups of level $\ell$.
Moreover, the kernel of any linear lifting of $\HigProj$ contains $\Gamma(\operatorname{lcm}(\ell, 12))$.
\end{cor}
\begin{proof}
In view of \eqref{eq:kernel}, it suffices to show that for any $1 \leq \ell' < \ell$, $\Gamma(\ell') \not\subseteq \ker(\ol{\ourWeil})$. 
We prove this by showing $\ft^{\ell'} \in \Gamma(\ell')$ is not in $\ker(\ol{\ourWeil})$.
By definition, for any $\Om \in \AW$, $\ourWeilT(h_{\Om}) = q^{-(a,a)}h_{\Om}$ for any $a \in \Om$. Since $\A = \Y/\ell\Y$, the image $\ol{\alpha_1}$ of the simple root $\alpha_1$ is nonzero in $\A$, and we have $\ourWeilT(h_0) = h_0$ and $\ourWeilT(h_{W\ol{\alpha_1}}) = q^{-(\alpha_1, \alpha_1)} h_{W\ol{\alpha_1}} = q^{-2}h_{W\ol{\alpha_1}}$ as $\g$ is simply laced. 
Since $\operatorname{ord}(q) = \ell$ is odd, $q^{-2\ell'} \ne 1$, so $\ourWeilT^{\ell'} = \ourWeil(\ft^{\ell'})$ cannot be a scalar matrix. In fact, the ordinary and projective orders of $\ourWeilT$ are both $\ell$, and the same holds for $\LMT|_{\zhig(\ul)}$ by \eqref{eq:T},
since $q^{\ell(\rho,\rho)}=1$.
This proves the first statement.

For the second statement, by Remark \ref{rem:sign-and-lambda-v} (3), any linear lifting of $\HigProj$ is of the form $\chi\ot\HigRep_{\varpi,\vartheta}$ for a character $\chi$ of $\SL_2(\Z)$, and $\Gamma(12) \subseteq \ker(\chi)$ by Remark \ref{rem:liftings}. Hence its kernel contains $\Gamma(\ell)\cap\Gamma(12) = \Gamma(\operatorname{lcm}(\ell,12))$.
\end{proof}

\subsection{The Fourier transform}\label{subsec:fourier-computation}
In this subsection, we determine the matrix coefficients of $\LMS'$ with respect to the basis $\{\qch_{p_{\Om}}: \Om \in \AW\}$ of $\qch(\sfP)$, or equivalently, those of $\LMS$ with respect to the basis  $\{z_{\Om}: \Om \in \AW\}$ of $\zhig$. 
% We first compute the central elements $C_V=J(\qch_V)$ and their block eigenvalues in \eqref{eq:HC}; these supply the test elements for the trace identity below.

Recall that since $\g$ is simply laced and $(\alpha,\alpha)=2$ for all $\alpha\in\Phi$, we have $\brkt{\lambda,\alpha^\vee}=(\lambda,\alpha)$ for all $\lambda\in\X$ and $\alpha\in\Phi$.

For $b\in\A$, define the character $t_b\in\operatorname{Hom}(\A,\C^\times)$ by
\begin{equation}\label{eq:tb}
t_b(a)=q^{-2(a,b)}=B(a,b)^{-1},\qquad a \in \A,
\end{equation}
where $B$ is the bicharacter of $(\A, Q)$, see \eqref{eq:rootdata-QB}.
Moreover, for $f = \sum_{a \in \A} f_a e_a \in \C[\A]$, define 
\begin{equation}
f(t_b) := \sum_{a \in \A} f_a t_b(a) =  \sum_{a \in \A} f_a q^{-2(a,b)}.
\end{equation}
In particular, for $V\in \ul\dmod$, let $V = \bigoplus_{a \in \A} V_a$ be its weight decomposition. Then, 
\begin{equation}\label{eq:chiV-tb}
\ol{\ch}([V])(t_b) = \sum_{a \in \A} m_a q^{-2(a,b)}
\end{equation}
where $m_a = \dim V_a$. 

\begin{defn}
Denote $C := J \circ \qch: \sfR \to \zl(\ul)$, and for any $x \in \sfR$, write 
\begin{equation} 
C_{x} := J(\qch_x).
\end{equation} 
The \emph{Harish-Chandra center} of $\ul$, denoted by $\zl_{\HC}(\ul) := J\bigl(\qch(\sfR)\bigr) \subseteq \zl(\ul)$, is the image of $C$.
\end{defn}

\begin{lem}\label{lem:Cxy}
The map $C$ is an algebra homomorphism. In other words, we have $C_x C_y = C_{xy}$ for any $x, y \in \sfR$.
\end{lem}
\begin{proof}
The pivot element $g = K_{2\rho} \in \ul$ satisfies $S^2(h) =ghg^{-1}$ for all $h \in \ul$. 
Hence, for any $x \in \sfR$ and $h, h' \in \ul$, we have 
\begin{equation}
\qch_x(hh') = \ch_x(g^{-1}hh') = \ch_{x}(h'g^{-1}h) = \ch_x(g^{-1}h'g^{-1}hg) = \qch_{x}(h'S^{-2}(h))
\end{equation}
where the second and third equalities follow from the cyclicity of $\ch_x$. 
Hence, 
\[
\qch(\sfR) \subseteq \{f \in \ul^*: f(hh') = f(h' S^{-2}(h)) \text{ for all } h, h' \in \ul\}.
\] 
By \cite[Prop.\ 3.3]{Dri89}, the latter is a subalgebra of $\ul^*$, and the restriction of $J$ to it is an algebra homomorphism into $\zl(\ul)$. Since $\qch$ is also an algebra homomorphism, so is $C = J \circ \qch$.
\end{proof}

\begin{lem}\label{lem:HC-evaluation}
For any $V \in \ul\dmod$, and any $\mu \in \X_\ell$, we have
\begin{equation}\label{eq:HC}
S(C_{[V]})|_{L(\mu)}=\ol\ch[V](t_b) \cdot \id_{L(\mu)}
\end{equation} 
where $b=\overline{\mu+\rho} \in \A$.
\end{lem}
\begin{proof}
By Lemma \ref{lem:R-triangular}, $R_{21}R$ can be written in the following form: 
\begin{equation}
R_{21}R = \sum_{\star} \gamma_{\star} \cdot K_{a}F_{\bfm}E_{\bfn} \otimes E_{\bfm}F_{\bfn}K_{b}
\end{equation}
for some $\gamma_{\star} \in \C$, where for simplicity we use $\star$ to denote the tuple of multi-indices $\bfm, \bfn$, and $a, b \in \A$. 
Then
\begin{equation}
\begin{aligned}
 S(C_{[V]}) & = S((\qch_V \ot \id)R_{21}R)
= \sum_{\star} \gamma_{\star} \cdot \qch_V(K_{a}F_{\bfm}E_{\bfn}) \cdot S(E_{\bfm}F_{\bfn}K_{b})\\ 
 & = \sum_{\star} \gamma_{\star} \cdot \qch_V(K_{a}F_{\bfm}E_{\bfn}) \cdot S(K_{b})S(F_{\bfn})S(E_{\bfm}).
\end{aligned}    
\end{equation}
Since $S(C_{[V]}) \in \zl(\ul)$, to understand the action of $S(C_{[V]})$ on $L(\mu)$, it suffices to analyze its action on the highest weight vector $v_\mu$. 

Observe that if $\mathbf m\ne0$, then $S(E_{\bfm})(v_\mu) = 0$, so we only have to consider the action on $v_\mu$ of the summands of $S(C_{[V]})$ with $\bfm=0$. 
Among the remaining terms, if $\bfn \ne 0$, then $\qch_V(K_a E_\bfn) = \Tr_V(g^{-1}K_a E_\bfn) = 0$.
Indeed, $\ul$ is a finite-dimensional $\Z$-graded algebra with $\deg K_i = 0$ and $\deg E_\beta = -\deg F_\beta= \brkt{\beta, \rho^\vee}$ for any $\beta \in \Phi_+$.
Thus, if $\bfn \ne 0$, then $\deg(g^{-1}K_a E_\bfn) \ne 0$, which means $g^{-1}K_a E_\bfn$ is nilpotent in $\ul$, hence is traceless on $V$.
Therefore, we have 
\begin{equation}
S(C_{[V]})(v_\mu) = S\bigg((\qch_V \ot \id)((R_0)_{21}R_{0})\bigg)(v_\mu).
\end{equation}
By construction (see \eqref{eq:torus-idempotent}),  $\{\1_{\xi} : \xi \in \A\}$ is a set of orthogonal idempotents. 
Hence, 
\begin{equation}
(R_0)_{21}R_{0} = \sum_{\xi, \nu \in \A}  q^{2(\xi, \nu)} \1_{\nu}\ot \1_{\xi}.
\end{equation}
Moreover, let $V = \bigoplus_{\eta \in \A} V_{\eta}$ be the weight decomposition of $V$, then for any $\nu \in \A$ and $w_{\eta} \in V_{\eta}$, we have 
\begin{equation}
\1_\nu(w_{\eta}) = \frac{1}{N}\sum_{\gamma \in \A} q^{-(\gamma, \nu)} K_{\gamma}(w_{\eta}) = \frac{1}{N}\sum_{\gamma \in \A} q^{(\gamma, \eta-\nu)} \cdot w_{\eta} = \delta_{\eta, \nu} w_{\eta},
\end{equation}
so $\qch_V(\1_\nu)=\Tr_V(g^{-1} \1_{\nu}) = q^{-2(\rho, \nu)}m_{\nu}$ with $m_{\nu} = \dim(V_{\nu})$, where we recall that $g = K_{2\rho}$. Note also that $S(\1_\xi) = \frac1N\sum_{\gamma \in \A} q^{-(\gamma,\xi)}K_\gamma^{-1} = \1_{-\xi}$ by \eqref{eq:torus-idempotent}. 
Therefore, 
\begin{equation}
\begin{aligned}
S(C_{[V]})(v_\mu) 
=& \sum_{\xi, \nu \in \A} q^{2(\xi, \nu)} \cdot q^{-2(\rho, \nu)} \cdot m_{\nu} \cdot S(\1_{\xi})(v_\mu)\\
=& \sum_{\xi, \nu \in \A} q^{2(\xi, \nu)} \cdot q^{-2(\rho, \nu)} \cdot m_{\nu} \cdot \left(\frac{1}{N}\sum_{\gamma \in \A} q^{-(\gamma, \xi)} K^{-1}_{\gamma}(v_\mu)\right)\\
=& \sum_{\xi, \nu \in \A} q^{2(\xi, \nu)} \cdot q^{-2(\rho, \nu)} \cdot m_{\nu} \cdot \left(\frac{1}{N}\sum_{\gamma \in \A} q^{-(\gamma, \xi)-(\gamma, \ol\mu)} \right) \cdot v_{\mu}\\ 
=& \sum_{\xi, \nu \in \A} q^{2(\xi, \nu)} \cdot q^{-2(\rho, \nu)} \cdot m_{\nu} \cdot \delta_{\xi, -\ol{\mu}} \cdot v_{\mu}  \\
= & \sum_{\nu \in \A} q^{-2(\ol{\rho+\mu}, \nu)} \cdot m_{\nu} \cdot v_{\mu}
= \ol\ch[V](t_b) v_{\mu},
\end{aligned}
\end{equation}
where $b = \ol{\rho+\mu}$ and the last equality is \eqref{eq:chiV-tb}.
\end{proof}

\begin{cor}\label{cor:qch-SCV-g}
Let $V \in \ul\dmod$. 
For any $\Om \in \AW$, and any $x \in \sfR_{\Om}$, we have 
\begin{equation}\label{eq:qch-SCV}
\qch_x(S(C_{[V]})g) = \dim(x) \cdot \ol\ch[V](t_b)    
\end{equation}
for any $b \in \Om$. 
\end{cor}
\begin{proof}
Let $\mu \in \X_{\ell}$ be such that $\Om_{\mu} = \Om$, and put $b_\mu := \ol{\mu+\rho} \in \Om$. By Lemma \ref{lem:HC-evaluation}, the central element $S(C_{[V]})$ acts on $L(\mu)$ by the scalar $\ol{\ch}[V](t_{b_\mu})$, so 
\begin{equation*}
\qch_{L(\mu)}(S(C_{[V]})g) = \Tr_{L(\mu)}(g^{-1}S(C_{[V]})g) = \dim L(\mu)\cdot\ol{\ch}[V](t_{b_\mu}).
\end{equation*}
Since $\sfR_{\Om}$ is spanned by the classes of such simple modules, by linearity, it remains to show that $\ol{\ch}[V](t_{b_\mu}) = \ol{\ch}[V](t_b)$ for any $b \in \Om$. As $b_\mu$ and $b$ lie in the same $W$-orbit, this follows from
\begin{equation}\label{eq:same-ol-ch}
\ol{\ch}[V](t_{wb}) =\ol{\ch}[V](t_{b}) \qquad\text{for all $w\in W$ and $b \in \A$,}
\end{equation}
which in turn holds by \eqref{eq:chiV-tb} and the $W$-invariance of the form $(-,-)$, because $\dim(V_{wa}) = \dim(V_{a})$ for all $a \in \A$ (recall that $\ol{\ch}[V] \in \C[\A]^W$ by \eqref{eq:ol-ch}). 
\end{proof}

\begin{eg}[Block scalars for $\s_2$]\label{eg:sl2-HC}
Take $V=L(1)$. By \eqref{eq:HC}, the scalar by which $S(C_{[V]})$ acts on $L(\mu)$ is
\[
 h_1(t_b)=q^b+q^{-b},\qquad b=\overline{\mu+1}.
\]
Its values on the blocks $O_0,O_1,O_2$ are $2$, $u=q+q^{-1}$ and $v=q^2+q^{-2}$, respectively. For instance, $L(0)$ and $L(3)$ give the same value $u$ because their shifted residues are $1$ and $-1$. Thus \eqref{eq:qch-SCV} gives $\qch_{p_1}(S(C_{[V]})g)=10u$.
\end{eg}

Recall that we have a commutative diagram
\begin{equation}
\begin{gathered}
\xymatrix@C=5em@R=3em{
\qch(\sfP) \ar[r]^-{\LMS'} \ar[dr]^-{J}
& \qch(\sfP) \\
\zhig \ar[u]^-{\phi} \ar[r]_-{\LMS}
& \zhig \ar[u]_-{\phi}}
\end{gathered}
\end{equation}
and that our goal is to extract information of $\LMS$ from that of $\LMS'$. 

For $\Om \in \AW$, write 
\begin{equation}\label{eq:Fourier-character-matrix}
\LMS'(\qch_{p_\Om})
=\sum_{\Om' \in \AW} s_{\Om' \Om}\qch_{p_{\Om'}}.
\end{equation}
For any $V \in \ul\dmod$, we evaluate this equality at $S(C_{[V]})g$. 
By Corollary \ref{cor:qch-SCV-g} and \eqref{eq:dim}, the right-hand side of \eqref{eq:Fourier-character-matrix} evaluates to
\begin{equation}\label{eq:char-eval}
\sum_{\Om'} s_{\Om' \Om} \qch_{p_{\Om'}}(S(C_{[V]})g) 
=  \sum_{\Om'}s_{\Om' \Om} \cdot \ol{\ch}[V](t_{c_{\Om'}}) \cdot d_0 |\Om'|
\end{equation}
for any choice $\{c_{\Om'}: \Om' \in \AW\}$ of a complete set of representatives of the orbits, where $d_0=\dim \St$. 

Now we evaluate the left-hand side of \eqref{eq:Fourier-character-matrix} at $S(C_{[V]})g$. 
Recall  the functional $e_{0}^*$ on $\C[\A]^W$ from Definition \ref{def:aug-and-e0-map}.

\begin{lem}\label{lem:F'-D-e0}
For any $V \in \ul\dmod$ and $\Om \in \AW$, we have 
\begin{equation}
 \LMS'(\qch_{p_{\Om}})(S(C_{[V]})g) = \kappa \cdot e_{0}^*(\ol{\ch}[V] h_\Om).
\end{equation}
\end{lem}
\begin{proof}
Recall that $\LMS' = \phi J$ and $\phi(z)(h) = \ld(S(z)h)$. By Lemma \ref{lem:Cxy} and the commutativity of $\zl(\ul)$,  we have $S(C_{p_\Om})S(C_{[V]}) = S(C_{[V]}C_{p_\Om}) = S(C_{[V]\cdot p_\Om})$, and so
\begin{equation}
\begin{aligned}
 \LMS'(\qch_{p_{\Om}})(S(C_{[V]})g) & =\lambda\bigl(S(J(\qch_{p_\Om}))S(J(\qch_{V}))g\bigr)\\
 & = \lambda\bigl(S(J(\qch_{[V]\cdot p_\Om}))g\bigr) = D([V]\cdot p_\Om),
\end{aligned}
\end{equation}
where we recall $D: \sfR \to \C$ from Definition \ref{def:D-map}. 
Since the restriction homomorphism $r: \sfS \to \sfR$ is surjective, we may pick an $\widetilde{x} \in \sfS$ such that $r(\widetilde{x}) = [V]$, then by Lemma \ref{lem:V-functional}, we have
\begin{equation}
 D([V]\cdot p_\Om) = \kappa \cdot \operatorname{mult}_{\St}([V] \cdot p_{\Om}) =  \kappa \cdot \operatorname{mult}_{\St}(r(\widetilde{x}) \cdot p_{\Om}) = \kappa \cdot e_0^*(\ol{\ch}[V] h_\Om),
\end{equation}
where the last equality follows from Lemma~\ref{lem:block} and $\pi = \ol{\ch} \circ r$.
\end{proof}

Therefore, combining \eqref{eq:char-eval} with Lemma \ref{lem:F'-D-e0}, we have 
\begin{equation}\label{eq:master}
 d_0\sum_{\Om'} s_{\Om'\Om} \cdot |\Om'| \cdot \ol{\ch}[V](t_{c_{\Om'}})
 =\kappa \cdot e_{0}^*(\ol{\ch}[V] h_\Om),
\end{equation}   
for all $V \in \ul\dmod$ and $\Om \in \AW$.

We have finally reached the crucial step.
\begin{prop}\label{prop:Sraw}
Using the notations above, we have 
\begin{equation}\label{eq:Sraw}
s_{\Om' \Om}=\frac{\kappa}{d_0 N}\sum_{a\in \Om} q^{-2(a,b)}
\end{equation}
for any $b \in \Om'$.
\end{prop}
\begin{proof}
For any $V \in \ul\dmod$, write $\ol{\ch}[V]=\sum_{c\in\A} m_c e_c$ and recall that
$h_\Om=\sum_{a\in \Om} e_a$. 
Since $e_ce_a=e_{c+a}$ in the group algebra $\C[\A]$, we have
\begin{equation}
 \ol{\ch}[V]h_\Om
 =\sum_{c\in\A}\sum_{a\in \Om}m_c e_{c+a}.
\end{equation}
Then, by the definition of $e_0^*$ and the orthogonality of characters of $\A$ (recall that $(a, b) \mapsto q^{-2(a,b)}$ is a nondegenerate bicharacter on $\A$), we have
\begin{equation}
e_{0}^*(\ol{\ch}[V]h_\Om)
 =\sum_{c\in\A}\sum_{a\in \Om} m_c\,\delta_{c+a,0} = \frac{1}{N}\sum_{b\in \A}\sum_{c\in \A}\sum_{a\in \Om} m_cq^{-2(c+a,b)}.
\end{equation}
Therefore, 
\begin{equation}\label{eq:orthog}
\begin{aligned}
 e_{0}^*(\ol{\ch}[V]h_\Om) 
& = \frac{1}{N}\sum_{b\in \A} \left(\sum_{c\in \A} m_cq^{-2(c,b)}\right) \left(\sum_{a\in \Om}q^{-2(a,b)}\right)  = \frac{1}{N}\sum_{b\in \A} \ol{\ch}[V](t_b) \sum_{a\in \Om}q^{-2(a,b)} \\
& =\frac{1}{N}\sum_{\Om' \in \AW} |\Om'| \cdot \ol{\ch}[V](t_{c_{\Om'}}) \sum_{a\in \Om}q^{-2(a,c_{\Om'})},
\end{aligned}
\end{equation}
where $\{c_{\Om'}: \Om' \in \AW\}$ is a complete set of representatives of the orbits, and the last equality follows from \eqref{eq:same-ol-ch}, applied to both $\ol{\ch}[V]$ and $h_\Om$. 

For any $\Om \in \AW$, let $t_{\Om} := \sum_{a \in \Om} t_a$, viewed as a linear functional $f \mapsto f(t_\Om) := \sum_{a \in \Om}f(t_a)$ on $\C[\A]^W$. 
Recall from \eqref{eq:orbit-F-inverse} and \eqref{eq:rootdata-QB} that the matrix coefficients of the invertible operator $\sqrt{N}\bigWeilS^{-1}|_{\C[\A]^W}$ with respect to the basis $\{h_{\Om}: \Om \in\AW\}$ are given by 
\begin{equation}\label{eq:Sinv-matrix}
\sqrt{N}\left(\bigWeilS^{-1}|_{\C[\A]^W}\right)_{\Om',\Om} = \sum_{a \in \Om} q^{-2(a, c_{\Om'})} = \frac{1}{|\Om'|}h_{\Om}(t_{\Om'}).
\end{equation}
Since the operator is invertible, so is the matrix $\big(h_{\Om}(t_{\Om'})\big)_{\Om', \Om}$, and hence $\{t_{\Om}: \Om \in \AW\}$ is a basis for $(\C[\A]^W)^*$.
Now for any $V \in \ul\dmod$, consider the column vector (recall \eqref{eq:same-ol-ch})
\begin{equation}
\Upsilon_V := \left(\ol{\ch}[V](t_{\Om})\right)_{\Om \in \AW} = \left(|\Om| \cdot \ol{\ch}[V](t_{c_\Om})\right)_{\Om \in \AW}.
\end{equation}
Since $\ol{\ch}: \sfR \to \C[\A]^W$ is surjective, $\sfR$ is spanned by the classes $[V]$, and $\{t_{\Om}\}$ is a basis for $(\C[\A]^W)^*$, we have $\operatorname{span}_{\C}\{\Upsilon_V: V \in \ul\dmod\} = \C^{\AW}$. 
By \eqref{eq:master} and \eqref{eq:orthog}, the two $|\AW|\times|\AW|$-matrices $\cM$ and $\cN$, defined by $\cM_{\Om'\Om} := s_{\Om'\Om}$ and $\cN_{\Om'\Om} := \frac{\kappa}{d_0 N}\sum_{a \in \Om} q^{-2(a, c_{\Om'})}$ respectively, satisfy 
\begin{equation}
    \cM^{\mathsf T} \cdot \Upsilon_V = \cN^{\mathsf T}\cdot \Upsilon_V
\end{equation}
for all $V \in \ul\dmod$, so $\cM = \cN$. 
In other words, 
\begin{equation}
    s_{\Om' \Om}=\frac{\kappa}{d_0 N}\sum_{a\in \Om} q^{-2(a,c_{\Om'})} = \frac{\kappa}{d_0 N}\sum_{a\in \Om} q^{-2(a,b)}
\end{equation}
for any $b \in \Om'$ by the $W$-invariance of $(-,-)$.
\end{proof}

\begin{eg}[Fourier inversion for $\s_2$]\label{eg:sl2-Fourier}
Since $d_0=N=5$, formula \eqref{eq:Sraw} gives the matrix of $\LMS'$ in the ordered basis $(\qch_{p_0},\qch_{p_1},\qch_{p_2})$ as
\[
 \frac{\kappa}{25}
 \begin{pmatrix}1&2&2\\1&u&v\\1&v&u\end{pmatrix}.
\]
For $V=L(1)$ and $\Om=O_1$, the second column and the block scalars of Example~\ref{eg:sl2-HC} give the left side of \eqref{eq:master} as
\[
 \frac{\kappa}{5}\bigl(1\cdot 2^2+2\cdot u^2+2\cdot v^2\bigr)
 =2\kappa=\kappa\,e_0^*(h_1^2).
\]
Here the weights $1,2,2$ are the orbit sizes, and $u^2+v^2=4+u+v=3$. We recover the two Steinberg factors in $[L(1)]p_1$.
\end{eg}

\subsection{The proof of Theorem \ref{thm:main-proj}}\label{subsec:proof}
Recall the linear isomorphisms among the following vector spaces of dimension $|\AW|$:
\begin{equation}
\vcenter{\xymatrix@C=4em@R=0.5em{
 \C[\A]^W
 & \zhig \ar[l]_-{\cU} \ar[r]^-{\phi}
 & \qch(\sfP) \\
 h_\Om = \cU(z_\Om)
 & z_\Om \ar@{|->}[l] \ar@{|->}[r]
 & \phi(z_\Om) = \qch_{p_\Om}
}}
\end{equation}
and recall that $\LMS' = \phi\LMS\phi^{-1}$.

\begin{prop}\label{prop:F-and-S}
We have 
\begin{equation}\label{eq:UFU-S-2}
  \cU\LMS\cU^{-1} = \frac{\kappa}{d_0 \sqrt{N}}\bigWeilS^{-1}|_{\C[\A]^W}.
\end{equation}
Moreover, $\kappa^2 = d_0^2 N$. 
\end{prop}
\begin{proof}
By definition and Proposition \ref{prop:Sraw}, for any $\Om \in \AW$, we have
\begin{equation}
\begin{aligned}
 \cU \LMS \cU^{-1}(h_\Om) & = \cU \phi^{-1} \LMS' \phi(z_\Om) = \cU \phi^{-1} \LMS'(\qch_{p_\Om})\\
 & =\ \cU \phi^{-1}\left(
    \frac{\kappa}{d_0N}
    \sum_{\Om'\in\AW}\sum_{a\in\Om}
    q^{-2(a,c_{\Om'})}\qch_{p_{\Om'}}
    \right)  = \cU\left(\frac{\kappa}{d_0N}\sum_{\Om'\in\AW}\sum_{a\in\Om}q^{-2(a,c_{\Om'})}z_{\Om'}\right)\\
&=\ \frac{\kappa}{d_0N}\sum_{\Om'\in\AW}\sum_{a\in\Om}q^{-2(a,c_{\Om'})}h_{\Om'} = \frac{\kappa}{d_0\sqrt{N}}\bigWeilS^{-1}(h_\Om),
\end{aligned}
\end{equation}
where the last equality follows from \eqref{eq:Sinv-matrix}. So \eqref{eq:UFU-S-2} is true.

Next, we compute $\kappa^2$. The idea is to compare two expressions for the action of the antipode $S$ on $z_0 := z_{\{0\}} = \phi^{-1}(\qch_{\St})$, using that $S|_{\zl} = \LMS^2|_{\zl}$ under our normalization of the integrals (see \eqref{eq:S4-center} and Convention \ref{conv:normalization}).

Recall that $\sigma_0=[\St]$ and $d_0 = \dim \St$.
By Lemma~\ref{lem:HC-evaluation}, we have
\begin{equation}
 S(C_{\sigma_0})|_{\St}
 = \ol{\ch}[\St](t_0)\cdot\id_{\St}
 = d_0\cdot\id_{\St}.
\end{equation}
Hence, for any $h\in\ul$, we have
\begin{equation}
\begin{aligned}
 \phi(C_{\sigma_0}z_0)(h)  & = \ld(S(z_0)S(C_{\sigma_0})h) 
 = \phi(z_0)(S(C_{\sigma_{0}})h)\\
& =\ \qch_{\St}(S(C_{\sigma_0})h) = d_0\qch_{\St}(h) = d_0\phi(z_0)(h),
\end{aligned}
\end{equation}
where the first equality uses that $S$ is an anti-homomorphism and that $C_{\sigma_0}$ is central. Since $\phi$ is injective, we obtain
\begin{equation}\label{eq:C0z0}
 C_{\sigma_0}z_0=d_0z_0.
\end{equation}
Moreover, by \eqref{eq:UFU-S-2} and \eqref{eq:S4-center}, we have
\begin{equation}
 S(z_0)=\LMS^2(z_0)
 =\frac{\kappa^2}{d_0^2N}\cU^{-1}\bigWeilS^{-2}\cU(z_0)
 =\frac{\kappa^2}{d_0^2N}\cU^{-1}\bigWeilS^{-2}(h_0)
 =\frac{\kappa^2}{d_0^2N}z_0,
\end{equation}
where the last equality follows from $\bigWeilS^{-2}(h_0)=h_0$ (see \eqref{eq:weil-inverse}).
Since $\LMS(z_0)=J(\phi(z_0)) = J(\qch_{\St})=C_{\sigma_0}$, and $S|_{\zl} = \LMS^2|_{\zl}$ commutes with $\LMS|_{\zl}$, we have
\begin{equation}
 S(C_{\sigma_0})=S(\LMS(z_0))
 =\LMS(S(z_0))=\frac{\kappa^2}{d_0^2N}C_{\sigma_0}.
\end{equation}
Hence, we have on the one hand
\begin{equation}
S(C_{\sigma_0} z_{0}) = d_0S(z_0) = \frac{\kappa^2}{d_0^2N}\cdot d_0z_0,
\end{equation}
and on the other hand 
\begin{equation}
S(C_{\sigma_0} z_{0}) = S(z_0)S(C_{\sigma_{0}}) = \left(\frac{\kappa^2}{d_0^2N}\right)^2 C_{\sigma_{0}}z_0 = \left(\frac{\kappa^2}{d_0^2N}\right)^2 \cdot d_0z_0.
\end{equation}
Comparing the two expressions, and using $z_0\ne0$ and $\kappa \ne 0$ (Lemma \ref{lem:V-functional}), we get $\frac{\kappa^2}{d_0^2N} = 1$, i.e., $\kappa^2 = d_0^2N$.
\end{proof}

\begin{prop}\label{prop:D-and-T}
We have $\cU\LMT\cU^{-1} = q^{(\rho,\rho)}\bigWeilT|_{\C[\A]^{W}}$.
\end{prop}
\begin{proof}
Pick arbitrarily $\Om \in \AW$ and $a \in \Om$. 
For any $\mu \in \X_{\ell}$, such that $\Om_{\mu} = \Om$ (i.e., $\ol{\mu+\rho} \in \Om$, see \eqref{eq:extended-orbit-identification}), the action of the ribbon element $v$ on the simple module $L(\mu)$ is given by 
\begin{equation}\label{eq:v-L-mu}
v|_{L(\mu)} = q^{-(\mu,\mu+2\rho)}\id_{L(\mu)} = q^{(\rho,\rho)}Q(\ol{\mu+\rho})
\id_{L(\mu)} = q^{(\rho,\rho)}Q(a)\id_{L(\mu)}.
\end{equation}
Indeed, the first equality is \eqref{eq:v-on-simple} (compare \cite[(A.3.1)]{Lyu}). The second equality follows from $(\mu, \mu+2\rho) = (\mu+\rho, \mu+\rho) - (\rho,\rho)$ and $Q(\ol{\mu+\rho}) = q^{-(\mu+\rho,\mu+\rho)}$, and the third follows from the $W$-invariance of $Q$, as $\ol{\mu+\rho}$ and $a$ lie in the same $W$-orbit $\Om$.

Consequently, $v$ acts as the scalar $q^{(\rho,\rho)}Q(a)$ on every simple module $L(\mu)$ with $\Om_\mu = \Om$, and hence $\qch_{L(\mu)}(vh) = \Tr_{L(\mu)}(g^{-1}vh) = q^{(\rho,\rho)}Q(a)\qch_{L(\mu)}(h)$ for all $h \in \ul$. 
By Lemma \ref{lem:block}, $p_\Om\in\sfR_\Om$ is a linear combination of the classes of such simple modules, so for any $h \in \ul$, we have
\begin{equation}\label{eq:shift-qch}
\qch_{p_{\Om}}(vh) = q^{(\rho,\rho)}Q(a)\qch_{p_{\Om}}(h).
\end{equation} 
Moreover, by \cite[Eqn.\ (9)]{CW}, for any $h \in \ul$ and $f \in \ul^*$, we have $S^{-1}(h)\phi^{-1}(f) = \phi^{-1}(f\leftharpoonup h)$, where $(f\leftharpoonup h)(h') = f(hh')$ for any $h' \in \ul$.
Therefore, by $S(v) = v$ and \eqref{eq:shift-qch}, we have
\begin{align}
\LMT(z_\Om) & = v \cdot \phi^{-1}(\qch_{p_{\Om}}) = S^{-1}(v)\cdot \phi^{-1}(\qch_{p_{\Om}}) = \phi^{-1}(\qch_{p_{\Om}}\leftharpoonup v) \nonumber \\
&= q^{(\rho,\rho)} Q(a) \phi^{-1}(\qch_{p_{\Om}}) = q^{(\rho,\rho)} Q(a) z_{\Om},
\end{align}
which immediately implies $\cU\LMT\cU^{-1}(h_\Om) =\cU\LMT(z_\Om) =q^{(\rho,\rho)}Q(a)h_\Om
 =q^{(\rho,\rho)}\bigWeilT(h_\Om)$.
\end{proof}

We conclude this section with the proof of Theorem \ref{thm:main-proj}.

\begin{proof}[Proof of Theorem \ref{thm:main-proj}]
Equation \eqref{eq:S} and the equality for $\kappa^2$ follow from Proposition \ref{prop:F-and-S}, and Equation \eqref{eq:T} follows from Proposition \ref{prop:D-and-T}. For the last statement, recall that $\HigProj(\fs^{-1})$ and $\HigProj(\ft)$ are the classes of $\LMS|_{\zhig}$ and $\LMT|_{\zhig}$ in $\PGL(\zhig)$, while $\ol{\ourWeil}(\fs^{-1})$ and $\ol{\ourWeil}(\ft)$ are the classes of $\bigWeilS^{-1}|_{\C[\A]^W}$ and $\bigWeilT|_{\C[\A]^W}$ in $\PGL(\C[\A]^W)$. Hence, \eqref{eq:S} and \eqref{eq:T} show that $\cU$ intertwines $\HigProj$ and $\ol{\ourWeil}$ on the generators $\fs^{-1}$ and $\ft$ of $\SL_2(\Z)$, and the isomorphism between the projective representations follows.
\end{proof}

\subsection{Completion of the running example}\label{sec:completion}

\begin{eg}\label{eg:sl2-completion}
For $\s_2$, $(\rho,\rho)=1/2$ and a simple $L(n)$ has ribbon eigenvalue
\[
 q^{-n(n+2)/2}=q^{1/2}q^{-(n+1)^2/2}.
\]
For $a=1,2$, the two highest weights $a-1$ and $\ell-a-1$ in the block $O_a$ give the same value $q^{(1-a^2)/2}$. 

Let $z_a=\phi^{-1}(\qch_{p_a})$ as in \eqref{eq:zO}. At $\ell=5$, we have $d_0\sqrt{N} = 5\sqrt5$ and $\kappa = \pm 5\sqrt5$; we choose the sign in Convention \ref{conv:normalization} so that $\kappa = 5\sqrt5$ (see Remark \ref{rem:sign-and-lambda-v}). Then the matrices of $\LMS$ and $\LMT$ in the basis $(z_0,z_1,z_2)$ of $\zhig(\ul)$ are
\begin{equation}\label{eq:sl2-final-matrices}
 [\LMS]=\frac1{\sqrt5}
 \begin{pmatrix}1&2&2\\1&u&v\\1&v&u\end{pmatrix},
 \qquad[\LMT]=
 \begin{pmatrix}q^3&&\\&1&\\&&q \end{pmatrix}.
\end{equation}
Indeed, $1/2=3\pmod5$, so by \eqref{eq:T} the matrix of $\LMT$ is $q^{1/2}\operatorname{diag}(Q(0), Q(1), Q(2))=q^3\operatorname{diag}(1,q^2,q^3)$. The first column gives $\LMS z_0=5^{-1/2}(z_0+z_1+z_2)$, while the second gives $\LMS z_1=5^{-1/2}(2z_0+uz_1+vz_2)$. Under $\cU(z_a)=h_a$, these are exactly the formulas for $\bigWeilS h_0$ and $\bigWeilS h_1$ obtained from \eqref{eq:weil}, in agreement with \eqref{eq:S} because $\bigWeilS^{-1} = \bigWeilS$ on $\C[\A]^W$ by Example~\ref{eg:sl2-orbits}. In particular, $\LMS^2=1$ on $\zhig(\ul)$ in rank one, and the common ribbon scalar is removed by $\vartheta = q^{-(\rho,\rho)} = q^{-3}$: under $\cU$, $\vartheta\LMT$ corresponds to $\bigWeilT|_{\C[\A]^W} = \operatorname{diag}(1,q^2,q^3)$. With the opposite sign of $\kappa$, the matrix $[\LMS]$ is replaced by its negative. Note that $\phi$ and $\LMS$ depend on the normalization of the pair $(\Ld,\ld)$, which is made explicit in Appendix \ref{app:integral-normalization}.

The correspondence can be read in one table:
\[
\begin{array}{c|c|c|c|c}
 \Om &\text{simple highest weights}& p_\Om & \dim p_\Om &\LMT|_{\C z_\Om}\\\hline
 O_0&4&[L(4)]&5&q^3\\
 O_1&0,3&2[L(0)]+2[L(3)]&10&1\\
 O_2&1,2&2[L(1)]+2[L(2)]&10&q
\end{array}
\]
Thus $\mathsf{R}$ has dimension $5$, while the orbit space, the projective-character space, and the Higman ideal each have dimension $3$. 
\end{eg}

\appendix
\section{Normalization for integrals}
\label{app:integral-normalization}
In this appendix, we make Convention \ref{conv:normalization} explicit for $\ul = \ul_q(\g)$. We keep the notation of Section \ref{sec:quantum}; in particular, $N = |\A| = \ell^r$, $I = |\Phi_+|$, $\mathbf{t} = (\ell-1, \dots, \ell-1) \in \{0, \dots, \ell-1\}^I$, and $|\bfm| = \sum_i m_i\beta_i$ for $\bfm \in \{0, \dots, \ell-1\}^I$. We write $[m]_q := \frac{q^m-q^{-m}}{q-q^{-1}}$ and $[m]_q! := \prod_{i=1}^m [i]_q$. Note that $|\mathbf{t}| = 2(\ell-1)\rho$, whose image in $\A$ is $-2\rho$.

\paragraph{The monodromy matrix.}
Recall from Lemma \ref{lem:R-triangular} that the universal $R$-matrix of $\ul$ is of the form $R = R_{0}\Theta$. By \cite[Sec.\ 2.1]{DRGP20} (see the proof of Lemma \ref{lem:R-triangular} for the comparison with \cite[(A.2.1)]{Lyu}), we have
\[
	R_0=\sum_{\xi,\zeta\in \A}q^{(\xi,\zeta)} \1_\xi \otimes \1_\zeta
	\quad\text{and}\quad
	\Theta=\sum_{\mathbf m \in \{0, \dots, \ell-1\}^{I}} c_{\bfm}E_{\mathbf m}\otimes F_{\mathbf m}, 
    \]
where
\[
	c_{\bfm} = \prod_{i=1}^{I}\frac{(q-q^{-1})^{m_i}}{[m_i]_{q}!}q^{\frac{m_i(m_i-1)}{2}}.
\]
By \eqref{eq:K-commutes} and \eqref{eq:torus-idempotent}, for any $\xi \in \A$ and $\bfm \in \{0, \dots, \ell-1\}^I$, we have
\begin{equation}\label{eq:idempotent-commutes}
\1_\xi E_{\bfm} = E_{\bfm}\1_{\xi-|\bfm|}, \qquad \1_\xi F_{\bfm} = F_{\bfm}\1_{\xi+|\bfm|}.
\end{equation}
Therefore, the monodromy matrix $R_{21}R$ is given by
\begin{equation}\label{eq:monodromy-explicit}
\begin{aligned}
	R_{21}R=&\sum_{\xi,\zeta, \alpha, \beta\in \A}\ \sum_{\mathbf{m}, \mathbf{n}} q^{(\xi,\zeta)+(\alpha, \beta)} c_{\bfm}c_{\bfn}\cdot
	\1_\beta F_{\mathbf n}\1_\xi E_{\mathbf m}\otimes \1_\alpha E_{\mathbf n}\1_\zeta F_{\mathbf m}\\
	=&\sum_{\xi,\zeta, \alpha, \beta\in \A}\ \sum_{\mathbf{m}, \mathbf{n}} q^{(\xi,\zeta)+(\alpha, \beta)} c_{\bfm}c_{\bfn}\cdot
	F_{\mathbf{n}}\1_{\beta+|\mathbf{n}|} \1_\xi E_{\mathbf{m}}\otimes  E_{\mathbf{n}}\1_{\alpha-|\mathbf{n}|}\1_\zeta F_{\mathbf{m}}\\
	=&\sum_{\xi,\zeta\in \A}\ \sum_{\mathbf{m}, \mathbf{n}} q^{(\xi, \zeta)+(\zeta+|\mathbf{n}|, \xi-|\mathbf{n}|)}c_{\bfm}c_{\bfn}\cdot
	F_{\mathbf{n}}\1_{\xi}E_{\mathbf{m}}\otimes  E_{\mathbf{n}}\1_{\zeta}F_{\mathbf{m}},
\end{aligned}
\end{equation}
where $\bfm$ and $\bfn$ run over $\{0, \dots, \ell-1\}^{I}$.

\paragraph{The cointegral and the integral.}
By \cite[Sec.\ 2.1]{DRGP20} (see also \cite[Prop.\ A.5.1]{Lyu} and the proof of Lemma \ref{lem:V-functional}), a right cointegral of $\ul$ vanishes on all elements $F_{\bfn}K_\beta E_{\bfm}$ with $(\bfm, \bfn) \ne (\mathbf{t}, \mathbf{t})$; see \eqref{eq:lambda-zero}. The same holds for the PBW basis elements $E_{\bfm}K_\beta F_{\bfn}$ with $(\bfm, \bfn) \ne (\mathbf{t}, \mathbf{t})$: by the commutation relations between the $E_i$'s and the $F_j$'s, such an element is a linear combination of elements $F_{\bfn'}K_{\beta'} E_{\bfm'}$ with $|\bfm| - |\bfm'| = |\bfn| - |\bfn'| \in \sum_i \N\alpha_i$, so that $(\bfm', \bfn') \ne (\mathbf{t}, \mathbf{t})$. To determine its values on the remaining basis elements, note that by \eqref{eq:hopf}, 
\[
\Delta(E_{\mathbf{t}}K_\beta F_{\mathbf{t}}) \in E_{\mathbf{t}}K_\beta F_{\mathbf{t}} \ot K_{|\mathbf{t}|}K_\beta + \sum_{(\bfm,\bfn) \ne (\mathbf{t},\mathbf{t})}\ul^{0}E_{\bfm}\ul^{0}F_{\bfn} \ot \ul,
\]
and $K_{|\mathbf{t}|}K_\beta = K_{\beta-2\rho}$. Hence, the condition $(\ld \ot \id)\Delta(x) = \ld(x)1$ for a right cointegral forces $\ld(E_{\mathbf{t}}K_\beta F_{\mathbf{t}}) = 0$ unless $\beta = 2\rho$. Since the space of right cointegrals is one-dimensional, it follows that the functional $\ld_0$ below is a right cointegral. We start with $\ld_0$ and the two-sided integral $\Ld_0$ given by
\begin{equation}\label{eq:lambda-0}
\ld_0(E_{\mathbf{m}}K_{\beta}F_{\mathbf{n}})=\delta_{\mathbf{m},\mathbf{t}}\,\delta_{\mathbf{n},\mathbf{t}}\,\delta_{\beta, 2\rho},
\qquad 
\Ld_0=N q^{4(\rho,\rho)}\cdot E_{\mathbf{t}}\1_{2\rho}F_{\mathbf{t}}.
\end{equation}
By \eqref{eq:torus-idempotent}, we have
\begin{equation}\label{eq:lambda-0-idempotent}
\ld_0(E_{\mathbf{m}}\1_{\xi}F_{\mathbf{n}})=\frac{1}{N}q^{-(2\rho,\xi)}\delta_{\mathbf{m},\mathbf{t}}\,\delta_{\mathbf{n},\mathbf{t}}
\end{equation}
for all $\xi \in \A$, so that $\ld_0(\Ld_0) = q^{4(\rho,\rho)}q^{-(2\rho,2\rho)} = 1$. To see that $\Ld_0$ is an integral, recall that $\ul$ is unimodular, so a nonzero two-sided integral $\Ld'$ satisfies $E_i\Ld' = 0 = \Ld' F_i$ and $K_b\Ld' = \Ld'$ for all $i$ and all $b \in \A$. By the PBW theorem, $\ul$ is free as a left $\ul^{+}$-module and as a right $\ul^{-}$-module, and the elements of $\ul^{+}$ (resp.\ $\ul^{-}$) annihilated by all $E_i$ on the left (resp.\ by all $F_i$ on the right) are the multiples of $E_{\mathbf{t}}$ (resp.\ $F_{\mathbf{t}}$); hence $\Ld' \in E_{\mathbf{t}}\ul^{0}F_{\mathbf{t}}$. Finally, $\1_{2\rho}$ is the only weight projector for which $E_{\mathbf{t}}\1_{\xi}F_{\mathbf{t}}$ is invariant under left multiplication by all $K_b$: indeed, by \eqref{eq:K-commutes}, $K_bE_{\mathbf{t}}\1_\xi F_{\mathbf{t}} = q^{(b, \xi-2\rho)}E_{\mathbf{t}}\1_\xi F_{\mathbf{t}}$. Therefore $\Ld'$ is a multiple of $E_{\mathbf{t}}\1_{2\rho}F_{\mathbf{t}}$.

We also need the values of $\ld_0$ on elements written in the opposite order. Since $F_{\mathbf{t}}E_{\mathbf{t}} - E_{\mathbf{t}}F_{\mathbf{t}}$ is a linear combination of PBW basis elements $E_{\bfm}K_\beta F_{\bfn}$ with $(\bfm, \bfn) \ne (\mathbf{t}, \mathbf{t})$, by \eqref{eq:lambda-zero}, \eqref{eq:idempotent-commutes} and \eqref{eq:lambda-0-idempotent} we have 
\begin{align}\label{eq:lambda-0-opposite}
\ld_0(F_{\mathbf{n}}\1_{\xi}E_{\mathbf{m}})
& = \delta_{\mathbf{m},\mathbf{t}}\,\delta_{\mathbf{n},\mathbf{t}}\,\ld_0(F_{\mathbf{t}}E_{\mathbf{t}}\1_{\xi+2\rho}) = \delta_{\mathbf{m},\mathbf{t}}\,\delta_{\mathbf{n},\mathbf{t}}\,\ld_0(E_{\mathbf{t}}\1_{\xi+4\rho}F_{\mathbf{t}}) \nonumber \\
& =\frac{1}{N}q^{-(2\rho,\xi)-8(\rho,\rho)}\delta_{\mathbf{m},\mathbf{t}}\,\delta_{\mathbf{n},\mathbf{t}}.
\end{align}

\paragraph{The Drinfeld map on the cointegral.}
By \eqref{eq:monodromy-explicit} and \eqref{eq:lambda-0-opposite}, and using that the image of $|\mathbf{t}|$ in $\A$ is $-2\rho$, we have
\[
\begin{aligned}
	J(\ld_0)=&\ (\ld_0 \ot \id)(R_{21}R)
	= \sum_{\xi,\zeta\in \A}\ \sum_{\mathbf{m}, \mathbf{n}} q^{(\xi, \zeta)+(\zeta+|\mathbf{n}|, \xi-|\mathbf{n}|)}c_{\bfm}c_{\bfn}\cdot
	\ld_0(F_{\mathbf{n}}\1_{\xi}E_{\mathbf{m}})\,  E_{\mathbf{n}}\1_{\zeta}F_{\mathbf{m}}\\
	=&\ \frac{c_{\mathbf{t}}^2}{N}\sum_{\xi,\zeta\in \A}q^{(\xi, \zeta)+(\zeta-2\rho,\, \xi+2\rho)-(2\rho,\xi)-8(\rho,\rho)}\, E_{\mathbf{t}}\1_{\zeta}F_{\mathbf{t}}\\
	=&\ \frac{c_{\mathbf{t}}^2}{N}\sum_{\zeta\in \A}q^{2(\zeta,\rho)-12(\rho,\rho)}\Big(\sum_{\xi \in \A}q^{2(\xi, \zeta-2\rho)}\Big) E_{\mathbf{t}}\1_{\zeta}F_{\mathbf{t}}\\
	=&\ c_{\mathbf{t}}^2\, q^{-8(\rho,\rho)}\, E_{\mathbf{t}}\1_{2\rho}F_{\mathbf{t}}
	= \frac{c_{\mathbf{t}}^2}{N}\, q^{-12(\rho,\rho)}\,\Ld_0.
\end{aligned}
\]
Here, the fifth equality follows from the orthogonality of characters of $\A$, i.e., $\sum_{\xi \in \A}q^{2(\xi, \zeta-2\rho)} = N\delta_{\zeta, 2\rho}$, and the last one from the definition \eqref{eq:lambda-0} of $\Ld_0$. Moreover, since $\ell$ is odd, $\frac{(\ell-1)(\ell-2)}{2} \equiv 1 \pmod \ell$, so 
\[
c_{\mathbf{t}} = \left(\frac{q\,(q-q^{-1})^{\ell-1}}{[\ell-1]_{q}!}\right)^{|\Phi_{+}|}.
\]

\paragraph{The normalization.}
Let $c \in \C^\times$ be a square root of $\frac{c_{\mathbf{t}}^2}{N}q^{-12(\rho,\rho)}$, for instance,
\[
c=\frac{1}{\sqrt{N}}\left(\frac{q\,(q-q^{-1})^{\ell-1}}{[\ell-1]_{q}!}\right)^{|\Phi_{+}|}q^{-6(\rho, \rho)}.
\]
Then the pair
\[
\ld := \frac{1}{c}\,\ld_0, \qquad \Ld := c\,\Ld_0
\]
satisfies $\ld(\Ld) = 1$ and $J(\ld) = \frac{1}{c}\cdot c^2\Ld_0 = \Ld$, as required in Convention \ref{conv:normalization}. The other normalized pair is $(-\Ld, -\ld)$.

\bibliographystyle{abbrv}
{\small
\bibliography{references.bib}
}

\par\bigskip
\begingroup
\footnotesize

\noindent
\textsc{Liang Chang}, School of Mathematical Sciences and LPMC,
Nankai University, Tianjin, China\\
\textit{Email address:}
\texttt{changliang996@nankai.edu.cn}

\medskip
\noindent
\textsc{You Qi}, Department of Mathematics,
University of Virginia, Charlottesville, VA, United States\\
\textit{Email address:}
\texttt{you.qi@virginia.edu}

\medskip
\noindent
\textsc{Yilong Wang}, Beijing Institute of Mathematical Sciences
and Applications (BIMSA), Beijing, China\\
\textit{Email address:}
\texttt{wyl@bimsa.cn}

\endgroup
\end{document}